\documentclass{amsart}
\usepackage{amsmath,amssymb,amsthm,mathtools}
\usepackage[margin=1in]{geometry}
\usepackage{url}

\newtheorem{theorem}{Theorem}[section]
\newtheorem{lemma}[theorem]{Lemma}
\newtheorem{proposition}[theorem]{Proposition}
\newtheorem{corollary}[theorem]{Corollary}
\newtheorem{conjecture}[theorem]{Conjecture}
\theoremstyle{definition}
\newtheorem{definition}[theorem]{Definition}
\newtheorem{example}[theorem]{Example}
\newtheorem{method}[theorem]{Method}
\theoremstyle{remark}
\newtheorem{remark}[theorem]{Remark}

\DeclareMathOperator{\groth}{\mathfrak{G}}
\DeclareMathOperator{\Supp}{Supp}
\newcommand{\fgn}{\oplus}
\DeclareMathOperator{\sch}{\mathfrak{S}}
\DeclareMathOperator{\code}{code}
\newcommand{\Tom}[1]{\xRightarrow{#1}}

\title{Triple quantum $K$-theoretic Schubert calculus}
\author{Matthew J. Samuel}
\date{}

\begin{document}
\begin{abstract}
We give positive Pieri formulas and a computationally efficient
multiplication algorithm for quantum double Grothendieck polynomials
with independent coefficient alphabets. The Pieri rules describe
multiplication by one-column factorial Grothendieck polynomials and
their quantizations, with terms indexed by
classical or quantum Bruhat chains. Each coefficient is a monomial in the
quantum parameters times a polynomial with nonnegative integer
coefficients in $\beta$ and the formal differences
$(z_j-y_i)/(1+\beta y_i)$. This proves the Pieri case of Gao and Xiong's
triple Grothendieck positivity conjecture and of a quantum extension,
which we formulate for arbitrary products. To multiply arbitrary
factors, we re-express the second factor as an explicit prefactor times
a sum of double Schubert polynomials, then use their known transition
expansion to obtain a signed sum of products of factorial elementary
layer polynomials. The first factor is multiplied by these layers one
at a time using the Pieri formulas,
with intermediate results aggregated by dynamic programming. We prove
correctness and a $2^{O(n\log n)}$ running-time bound in a unit-cost
algebraic RAM model for factors indexed by $S_n$, and
describe its implementation in \texttt{schubmult},
including the simplifications available when
quantization or coefficient alphabets are omitted. We also extend
Kato's equivariant parabolic reduction to independent coefficient
alphabets using the classical Grothendieck Cauchy identity.
\end{abstract}
\maketitle

\section*{Introduction}

We give a computationally efficient method for multiplying arbitrary quantum double
Grothendieck polynomials with independent coefficient alphabets. The
method combines positive Pieri formulas, a re-expression of the second
factor using double Schubert polynomials with an explicit prefactor,
and a path expansion. It multiplies arbitrary factors through a sequence of
combinatorial transitions, merging equal intermediate states instead of
enumerating complete transition paths. Keeping the coefficient alphabets
independent is essential: it exposes a stronger positivity question than
non-equivariant multiplication and supplies the mixed-variable rules
needed to compose the transitions.

For $u,v\in S_\infty$, write
\[
\groth^q_u(x;y)\,\groth^q_v(x;z)
=\sum_{w,\eta}q^\eta C_{u,v}^{w,\eta}(y,z;\beta)\,\groth^q_w(x;y).
\]
Here $\beta$ is the Grothendieck deformation parameter, $q$ is the
alphabet of quantum parameters in the homogeneous normalization used
below, and $\eta$ ranges over finitely supported nonnegative degree
vectors. We conjecture that, for every $u,v,w$ and $\eta$,
\[
C_{u,v}^{w,\eta}(y,z;\beta)\in
\mathbb Z_{\ge0}[\beta]\left[
\frac{z_j-y_i}{1+\beta y_i}:i,j\ge1
\right].
\]
This is Conjecture~\ref{conj:quantum-triple-positive}.
At $q=0$ it becomes the triple Grothendieck positivity conjecture of
Gao and Xiong
\cite[Conjecture~2.12]{gao2025grahampositivitytripleschubert};
at $\beta=0$ it becomes triple quantum Schubert positivity, proved by
Xiao and Yue in the appendix to \cite{samuelquantum}, after the change
of coefficient signs dictated by our conventions. We prove the
classical and quantum Pieri cases: the first factor is arbitrary and
the second is a one-column factorial Grothendieck polynomial, quantized
in the quantum case. For arbitrary second factors, the algorithm
computes the entire expansion.

For classical products with independent coefficient alphabets, Fan,
Guo, and Xiong \cite{fan2025bumpless} give a positive pipe-puzzle formula
when the indexing permutations have separated descents. Their weights
establish Gao--Xiong positivity in that case.
The Pieri formulas here impose no descent restriction on the first factor
and also treat quantum products.

Grothendieck polynomials were introduced by Lascoux and Sch\"utzenberger
\cite{lascoux1982hopf} as polynomial representatives of Schubert structure
sheaf classes on flag varieties. The $\beta$-deformation of Fomin and
Kirillov \cite{fomin1994grothendieck} includes Schubert polynomials at
$\beta=0$ and the usual Grothendieck polynomials at $\beta=-1$.
Quantum $K$-theory, developed by Givental \cite{givental2000wdvv} and
Lee \cite{lee2004quantum}, leads to the quantum Grothendieck polynomials
of Lenart and Maeno \cite{lenart2006quantum}, the $K$-theoretic
counterparts of the quantum Schubert polynomials of Fomin, Gelfand,
and Postnikov \cite{fomin1997quantum}. Their interpretation as Schubert
representatives was established by Lenart, Naito, and Sagaki
\cite{lenart2024chevalley} in the non-equivariant case and by Maeno,
Naito, and Sagaki \cite{maeno2024presentation2} in the double case.
Our triple products retain the independent alphabets $y$ and $z$;
the diagonal specialization $z=y$ recovers equivariant multiplication.

\emph{Positive Pieri formulas.}
We use the one-column factorial Grothendieck
polynomials $\mathcal E_{p,k}(x;z)$, $0\le p\le k$, and their quantizations
$\mathcal E^q_{p,k}(x;z)$. They belong to McNamara's
factorial family \cite{mcnamara2006factorial}, extending the
set-valued tableau theory of Buch \cite{buch2002LRgrass}.
Theorems~\ref{thm:factorial-pieri} and~\ref{thm:quantum-factorial}
give multiplication by these factors on arbitrary classical and quantum
double Grothendieck polynomials, respectively, with terms indexed by
Pieri chains. The quantum
formula uses the same equivariant weights as the classical formula,
with the quantum degree read from the chain. These weights are
generating functions of lattice paths with steps weighted by $\beta$,
$z_j\fgn\overline{y_i}=(z_j-y_i)/(1+\beta y_i)$, and
$1+\beta(z_j\fgn\overline{y_i})$. They are therefore subtraction-free
and computable by a short dynamic program, and they prove both the
classical and quantum Pieri cases of triple positivity
(Corollaries~\ref{cor:triple-pieri-positive}
and~\ref{cor:quantum-pieri-positive}).

The formulas fit into the sequence of $K$-theoretic multiplication rules
given by Lenart's Monk formula \cite{lenart2003monk},
Lenart--Sottile's marked-chain Pieri formula \cite{lenart2007pieri},
and Lenart--Postnikov's equivariant Chevalley formula
\cite{lenart2007affine}. Their independent coefficient alphabet also
allows us to derive the layer multiplication rules needed for general
products.

\emph{Multiplication of arbitrary factors.}
Section~\ref{sec:algorithm} turns the Pieri rules into the algorithm
implemented in \texttt{schubmult} \cite{schubmult}.
Proposition~\ref{prop:phantom} re-expresses the second factor as an explicit
$x$-dependent prefactor times a sum of double Schubert polynomials in the
formal inverses $\overline{x_i}$. Applying the known transition expansion
of \cite{samuelquantum} to each Schubert term and distributing the prefactor
among the layers gives a signed sum of products of factorial-elementary layer polynomials
$L_{p,k}$, or $L^q_{p,k}$ in the quantum case.
Their multiplication rules follow from the Pieri formulas by evaluating
factorial elementary symmetric polynomials in an explicit alphabet
determined by the chain. Shared transition dictionaries and dynamic
programming combine contributions at equal nodes without enumerating
complete transition paths. For inputs in $S_n$, Theorem~\ref{thm:time-complexity}
gives a running time of $2^{O(n\log n)}$, and the product
is supported on $S_{2n-1}$.
In the quantum case, a strict dominant shape ensures
that the factorization is compatible with quantization, which is not
multiplicative on arbitrary products.
Proposition~\ref{prop:algorithm-correct} proves the method correct in
exact arithmetic. The method accommodates ordinary or quantum
Grothendieck polynomials, with either, both, or neither coefficient
alphabet present; the absent features permit the simplifications in
Subsection~\ref{sec:variants}.

\emph{Relation to Schubert multiplication.}
Our earlier paper \cite{samuelalgorithms} analyzes the
\texttt{schubmult} algorithms for ordinary, double, quantum, and quantum
double Schubert products, including products with independent coefficient
alphabets. For inputs of minimal rank $n$, it gives a
$2^{O(n\log n)}$ bound and, in specified fixed-code-length cases,
polynomial bounds; the output coefficients are arithmetic circuits.
Grothendieck multiplication appeared there only as an interface
\cite[Appendix~A]{samuelalgorithms}, outside those bounds, and its
equivariant quantum $K$-Pieri rule was described as conjectural. Here we
prove that rule (Theorems~\ref{thm:quantum-top}
and~\ref{thm:quantum-factorial}) and give a Grothendieck multiplication
bound of $n^{O(1)}((2n-1)!\,n!)^2=2^{O(n\log n)}$. We do not establish
polynomial bounds for fixed-length codes.

\emph{Proofs and parabolic reduction.}
The classical proof combines the skew divided difference approach of
\cite{samuelmolev} with the coefficient-recurrence method of
\cite{samuelquantum}. A two-variable calculation forces the
equivariant factors of each coefficient, leaving an integer determined
by Lenart--Sottile chain uniqueness and the single-alphabet Pieri rule.
No equivariant Pieri formula is assumed. For the quantum formula,
cyclic rotation of values transports the classical chain calculation,
while the non-equivariant quantum Pieri rule of Naito and Sagaki
\cite{naito2024pieri} and a rigidity property of the equivariant
recurrence determine the coefficients.
Finally, Subsection~\ref{sec:parabolic} extends Kato's equivariant
parabolic reduction \cite{kato2026partial} to independent coefficient
alphabets. The proof uses the classical star-Cauchy identity
\cite[Theorem~4.3 and Section~7.4]{xiong2021cauchy} and preservation
of parabolic minimality under right Demazure factors. In the polynomial
quantum $K$-theory ring, the reduction sums over output cosets and sets
the Levi Novikov variables to $1$.

Section~\ref{sec:conventions} fixes conventions.
Section~\ref{sec:classical} proves the classical Pieri
formula and its positivity. Section~\ref{sec:quantum} treats
quantization, quantum positivity, and parabolic reduction.
Section~\ref{sec:algorithm} gives the multiplication algorithm and its
specializations.

\section{Conventions}\label{sec:conventions}

Let $\beta$ be a formal parameter, and write
\[
a\fgn b = a+b+\beta ab,
\qquad
\overline{a}=\frac{-a}{1+\beta a}
\]
for the multiplicative formal group law and its formal inverse. Permutations are in
one-line notation, $\ell(u)$ denotes the inversion length, and $t_{ab}$ exchanges
positions $a<b$. We use the double Grothendieck polynomials $\groth_u(x;y)$ with
the normalization of \cite[Section~7.2]{mcnamara2006factorial}:
\[
\groth_{w_0}(x;y)=\prod_{i+j\le n}(x_i\fgn y_j),
\qquad
\groth_{us_i}(x;y)=\pi^\beta_i\groth_u(x;y)
\quad\text{if }\ell(us_i)<\ell(u),
\]
where $\partial^x_if=(f-s^x_if)/(x_i-x_{i+1})$ is the divided difference
operator and
\[
\pi^\beta_i f=\partial^x_i\bigl((1+\beta x_{i+1})f\bigr)
=\frac{(1+\beta x_{i+1})f-(1+\beta x_i)s_i^x f}{x_i-x_{i+1}}.
\]
Thus $\groth_{21}(x;y)=x_1\fgn y_1$.
Coefficients are taken in
\[
R=\mathbb Z[\beta,y_1,y_2,\ldots]
  [(1+\beta y_a)^{-1}:a\ge1].
\]
We temporarily invert $\beta$ in the proof, and remove this localization
at the end. We use the standard stable Grothendieck basis over this
coefficient ring and its diagonal vanishing
$\groth_w(\overline y;y)=\delta_{w,e}$, where $e$ is the identity permutation.
This is the restriction at the identity fixed point in the usual
equivariant $K$-theoretic realization; see \cite{lenart2007affine}.

Let $z=(z_1,z_2,\ldots)$ be a third alphabet. For $0\le p\le k$, the
factorial elementary symmetric polynomial is
\[
E_{p,k}(x;z)
=\sum_{1\le i_1<\cdots<i_p\le k}\ \prod_{j=1}^p\bigl(x_{i_j}-z_{i_j-j+1}\bigr).
\]
We set $E_{0,0}=1$ and $E_{p,k}=0$ unless $0\le p\le k$.
Let $c[p,k]=s_{k-p+1}s_{k-p+2}\cdots s_k$ be the Grassmannian permutation
with Lehmer code $(0^{k-p},1^p)$. The $K$-theoretic deformation of
$E_{p,k}$ used here is the \emph{one-column factorial Grothendieck
polynomial}
\[
\mathcal E_{p,k}(x;z)=\groth_{c[p,k]}(x;z)\in\mathbb Z[\beta][x,z].
\]
This is the one-column case of the factorial Grothendieck polynomials
of \cite[Definition~4.1]{mcnamara2006factorial}.
Since $c[p,k]$ has no descent outside position $k$, $\mathcal E_{p,k}(x;z)$ is symmetric in
$x_1,\ldots,x_k$ and involves no other $x$ variables. Its only $z$ variables
are $z_1,\ldots,z_{k-p+1}$. Also $\mathcal E_{0,k}=1$ and
\[
\mathcal E_{k,k}(x;z)=\prod_{i=1}^k(x_i\fgn z_1).
\]
At $\beta=0$ it recovers the factorial elementary symmetric polynomial,
\[
\mathcal E_{p,k}(x;z)\big|_{\beta=0}=E_{p,k}(x;-z),
\]
the sign coming from the convention of $\groth_{w_0}$.
For $\beta\ne0$ the two families differ; for example,
\[
\mathcal E_{1,2}(x;0)=e_1(x_1,x_2)+\beta e_2(x_1,x_2).
\]

\begin{definition}[Marked $k$-Pieri support]\label{def:support}
For $u\in S_\infty$ and $k\ge 1$, let $\Supp_k(u)$ be the set of endpoints of
marked $k$-Pieri chains of Lenart--Sottile \cite{lenart2007pieri}
starting at $u$, allowing all numbers of marks. A chain is a saturated increasing
Bruhat chain
\[
u=u_0\lessdot u_1\lessdot\cdots\lessdot u_r=w,
\qquad
u_j=u_{j-1}t_{a_jb_j},\quad a_j\le k<b_j,
\]
with $b_1\ge\cdots\ge b_r$, whose covers are marked or unmarked subject to the
following conditions:
\begin{enumerate}
\item if $a_j=a_i$ for some $i<j$, then cover $j$ is unmarked;
\item if $j>1$ and
$\neg\bigl((b_j<b_{j-1})\lor(b_j=b_{j-1}\text{ and }a_j>a_{j-1})\bigr)$,
then cover $j-1$ is marked;
\item every cover in the maximal initial segment with equal $b_j$ and strictly
decreasing $a_j$ is marked (in particular, the first cover is marked).
\end{enumerate}
The support consists of endpoints admitting such a marking with at most $k$
marked covers. The empty chain is included, so $u\in\Supp_k(u)$.
The equivalence with the union of the supports of
$e_p(x_1,\ldots,x_k)\groth_u(x)$, for $0\le p\le k$, is proved in
Lemma~\ref{lem:single-leading}.
\end{definition}

\section{The classical Pieri formula}\label{sec:classical}

\subsection{The statements}\label{sec:statements}

For $u,w\in S_\infty$, consider the first $k$ positions of their one-line
notations. Define
\begin{align*}
F_k(u,w)&=\{i\le k:w(i)=u(i)\},\\
L_k(u,w)&=\{i\le k:u(i)=w(j)\text{ for some }j<i\},\\
O_k(u,w)&=\{1,\ldots,k\}\setminus\bigl(F_k(u,w)\cup L_k(u,w)\bigr).
\end{align*}
Thus $F_k$ consists of fixed window positions, $L_k$ records values that move
left within the window, and $O_k$ consists of values that leave the window or
move right within it. Put
\[
m_k(u,w)=k-|F_k(u,w)|,\qquad d(u,w)=\ell(w)-\ell(u).
\]
The coefficients are generating functions of weighted lattice paths. For
$j,a\ge1$ put
\[
R_{ja}=z_j\fgn\overline{y_a}=\frac{z_j-y_a}{1+\beta y_a},
\qquad
U_{ja}=1+\beta R_{ja}=\frac{1+\beta z_j}{1+\beta y_a}.
\]
For $i\in F_k(u,w)\cup O_k(u,w)$ and a level $j\ge1$, define the
\emph{stay} and \emph{drop} weights
\[
\bigl(\sigma_j(i),\delta_j(i)\bigr)=
\begin{cases}
\bigl(R_{j,u(i)},\ U_{j,u(i)}\bigr), & i\in F_k(u,w),\\
\bigl(U_{j,u(i)},\ \beta\,U_{j,u(i)}\bigr), & i\in O_k(u,w).
\end{cases}
\]
Fix $r\ge0$. For a sequence $\pi=(\pi_1,\ldots,\pi_s)$ of such positions
and a subset $C\subseteq[s]=\{1,\ldots,s\}$ with $|C|\le r$, put
$\nu_t=r+1-|C\cap[t-1]|$ and
\[
\mathrm{wt}_r(\pi;C)=\prod_{t\in[s]\setminus C}\sigma_{\nu_t}(\pi_t)
\prod_{t\in C}\delta_{\nu_t}(\pi_t).
\]
Thus $\pi$ is read from left to right starting at level $r+1$; the path
stays at its level after $t\notin C$ and drops one level after $t\in C$.
For $0\le r\le k$, define $W^{(r)}_{u,w}=W^{(r)}_{u,w}(y,z)$ as follows,
suppressing the dependence on $k$.
\begin{enumerate}
\item[(a)] If $O_k(u,w)\ne\varnothing$, let $i_0=\min O_k(u,w)$, and let
$\pi=(\pi_1,\ldots,\pi_s)$ be the decreasing list of
$(F_k(u,w)\cup O_k(u,w))\setminus\{i_0\}$, so
$s=|F_k(u,w)\cup O_k(u,w)|-1$. Then
\[
W^{(r)}_{u,w}=U_{1,u(i_0)}\sum_{C\subseteq[s],\ |C|=r}\mathrm{wt}_r(\pi;C).
\]
\item[(b)] If $O_k(u,w)=\varnothing$, set $W^{(k)}_{u,w}=1$. For
$0\le r<k$, put
\[
W^{(r)}_{u,w}=\sum_{h=k-r}^{k}\ \sum_{C\subseteq[h-1],\ |C|=h-k+r}
\mathrm{wt}_r\bigl((k,k-1,\ldots,k-h+1);C\bigr).
\]
\end{enumerate}
In (a) the paths end at level $1$. In (b), for $r<k$, a path stops at its
$(k-r)$th stay, which is its last step; there $\nu_h=k-h+1$. The case
$r=k$ is the empty path of weight $1$. Every
level used is at least $1$. Each $W^{(r)}_{u,w}$ is a sum of products of
$\beta$, the $R_{ja}$, and the $U_{ja}=1+\beta R_{ja}$, with $j\le r+1$.
A dynamic program over the states $(t,\nu_t)$ computes it with
$O(k(r+1))$ ring operations. For $r=0$ there are no drops and every level
is $1$, so
\begin{equation}\label{eq:W0}
W^{(0)}_{u,w}=\prod_{i\in F_k(u,w)}R_{1,u(i)}
\prod_{i\in O_k(u,w)}U_{1,u(i)}.
\end{equation}

\begin{theorem}[Triple $K$-theoretic Pieri formula]
\label{thm:factorial-pieri}
For $u\in S_\infty$ and $0\le p\le k$,
\begin{equation}\label{eq:factorial-pieri}
\groth_u(x;y)\,\mathcal E_{p,k}(x;z)
=\sum_{w\in\Supp_k(u)}
\beta^{\,d(u,w)-m_k(u,w)}\,
W^{(k-p)}_{u,w}(y,z)\,
\groth_w(x;y).
\end{equation}
Every coefficient lies in $R[z]$.
\end{theorem}

For $p=k$, \eqref{eq:W0} shows that the
coefficient in \eqref{eq:factorial-pieri} is
\begin{equation}\label{eq:Ekk-coeff}
\beta^{\,d(u,w)-m_k(u,w)}
\prod_{i\in F_k(u,w)}\bigl(z_1\fgn\overline{y_{u(i)}}\bigr)
\prod_{i\in O_k(u,w)}\frac{1+\beta z_1}{1+\beta y_{u(i)}}.
\end{equation}

The main step is an equivalent form of the case $p=k$. For it, define
the coefficient prefactor and alphabet
\begin{align*}
\rho_k(u,w)
&=\beta^{\,d(u,w)-m_k(u,w)}(-\beta)^{|L_k(u,w)|}
  \prod_{i\in O_k(u,w)}\frac{1}{1+\beta y_{u(i)}},\\
\mathcal{Y}_k(u,w)
&=\bigl(\overline{y_{u(i)}}:i\in F_k(u,w)\bigr)
  \,\sqcup\,\,
  \bigl(-1/\beta\bigr)^{[|L_k(u,w)|]}.
\end{align*}
Here $\sqcup$ denotes multiset union, and $a^{[r]}$ denotes $r$ copies of
$a$ (the empty multiset if $r=0$). The order of the entries in
$\mathcal{Y}_k(u,w)$ is immaterial.

\begin{proposition}[The top block]
\label{prop:top-pieri}
For $u\in S_\infty$, $k\ge1$, and an additional variable $t$ independent of
$x$ and $y$,
\begin{equation}\label{eq:top-pieri}
\groth_u(x;y)\prod_{i=1}^k(x_i+t)
=\sum_{w\in\Supp_k(u)}
\rho_k(u,w)
\prod_{Y\in\mathcal{Y}_k(u,w)}(Y+t)\;
\groth_w(x;y).
\end{equation}
The apparent negative powers of $\beta$ in the alphabet are canceled by the
factor $(-\beta)^{|L_k(u,w)|}$ in $\rho_k(u,w)$.
\end{proposition}

Multiplying out the alphabet, the coefficient
of $\groth_w(x;y)$ in \eqref{eq:top-pieri} can equivalently be written
\begin{equation}\label{eq:top-pieri-coeff}
\beta^{\,d(u,w)-m_k(u,w)}
\prod_{i\in F_k(u,w)}
\left(t-\frac{y_{u(i)}}{1+\beta y_{u(i)}}\right)
\prod_{i\in L_k(u,w)}(1-\beta t)
\prod_{i\in O_k(u,w)}\frac{1}{1+\beta y_{u(i)}}.
\end{equation}
The product over an empty set is $1$. Lemma~\ref{lem:maximal-marking}
below gives $d(u,w)\ge m_k(u,w)$ on the support, so this form is regular
at $\beta=0$.

Proposition~\ref{prop:top-pieri} is the case $p=k$ of
Theorem~\ref{thm:factorial-pieri}. Indeed, put
$t=z_1/(1+\beta z_1)$. Then $1-\beta t=(1+\beta z_1)^{-1}$ and
$x\fgn z_1=(1+\beta z_1)(x+t)$, so
$\mathcal E_{k,k}(x;z)=(1+\beta z_1)^k\prod_{i\le k}(x_i+t)$. Multiplying
\eqref{eq:top-pieri-coeff} by $(1+\beta z_1)^k$ gives
\eqref{eq:Ekk-coeff}, since $k=|F_k|+|L_k|+|O_k|$ and
\[
(1+\beta z_1)\left(t-\frac{y}{1+\beta y}\right)=z_1\fgn\overline{y}.
\]

\begin{example}
Take $u=21$ and $k=2$. The support is
$\{21,231,312,321\}$. For $p=2$, Proposition~\ref{prop:top-pieri} gives
\begin{align*}
(x_1+t)(x_2+t)\groth_{21}(x;y)
={}&(t+\overline{y_2})(t+\overline{y_1})\groth_{21}(x;y)\\
&+\frac{t+\overline{y_2}}{1+\beta y_1}\groth_{231}(x;y)
+\frac{t+\overline{y_1}}{1+\beta y_2}\groth_{312}(x;y)\\
&+\frac{1}{(1+\beta y_1)(1+\beta y_2)}\groth_{321}(x;y).
\end{align*}
In the form of Theorem~\ref{thm:factorial-pieri}, with
$\mathcal E_{2,2}(x;z)=(x_1\fgn z_1)(x_2\fgn z_1)$, \eqref{eq:W0} gives
\begin{align*}
\mathcal E_{2,2}(x;z)\groth_{21}(x;y)
={}&(z_1\fgn\overline{y_2})(z_1\fgn\overline{y_1})\groth_{21}(x;y)\\
&+(z_1\fgn\overline{y_2})\bigl(1+\beta(z_1\fgn\overline{y_1})\bigr)\groth_{231}(x;y)\\
&+(z_1\fgn\overline{y_1})\bigl(1+\beta(z_1\fgn\overline{y_2})\bigr)\groth_{312}(x;y)\\
&+\bigl(1+\beta(z_1\fgn\overline{y_1})\bigr)
\bigl(1+\beta(z_1\fgn\overline{y_2})\bigr)\groth_{321}(x;y).
\end{align*}
For $p=1$, we have $r=1$ and $\mathcal E_{1,2}(x;z)=\groth_{132}(x;z)$.
Here $d(u,w)=m_2(u,w)$ for every $w$ in the support. For $w=21$, case~(b)
of the definition of $W^{(1)}_{u,w}$ gives the paths $((2);\varnothing)$
and $((2,1);\{1\})$. For each other endpoint, case~(a) has $s=1$ and
$C=\{1\}$. Thus Theorem~\ref{thm:factorial-pieri} gives
\begin{align*}
\mathcal E_{1,2}(x;z)\groth_{21}(x;y)
={}&\bigl((z_1\fgn\overline{y_2})+(z_2\fgn\overline{y_1})
+\beta(z_1\fgn\overline{y_2})(z_2\fgn\overline{y_1})\bigr)\groth_{21}(x;y)\\
&+\bigl(1+\beta(z_1\fgn\overline{y_1})\bigr)
\bigl(1+\beta(z_2\fgn\overline{y_2})\bigr)\groth_{231}(x;y)\\
&+\bigl(1+\beta(z_1\fgn\overline{y_2})\bigr)
\bigl(1+\beta(z_2\fgn\overline{y_1})\bigr)
\bigl(\groth_{312}(x;y)+\beta\,\groth_{321}(x;y)\bigr).
\end{align*}
\end{example}

\subsection{The single-alphabet input}

\begin{lemma}[Uniqueness and the maximal marking]\label{lem:maximal-marking}
Suppose $w\in\Supp_k(u)$ and $w\ne u$. There is a unique underlying
unmarked chain admitting a marking in Definition~\ref{def:support}.
Its distinct first indices are exactly the moved positions in
$\{1,\ldots,k\}$. Consequently $d(u,w)\ge m_k(u,w)$, no admissible marking
has more than $m_k(u,w)$ marks, and there is exactly one admissible marking
with $m_k(u,w)$ marks.
\end{lemma}

\begin{proof}
Each upward cover $v\lessdot vt_{ab}$ with $a\le k<b$ strictly increases
the value in position $a$. Thus a position in the window is fixed at the
endpoint if and only if it is never used as a first index. In particular,
the number of distinct first indices is $m_k(u,w)$, at most the number
$d(u,w)$ of covers.

For uniqueness, order labels by
\[
(a,b)\prec(a',b')
\quad\Longleftrightarrow\quad
b>b'\ \text{ or }\ (b=b'\text{ and }a<a').
\]
If a first index has occurred previously, that cover must be unmarked,
and its label must precede the next label whenever there is a next
cover. Together with weakly decreasing second indices, these are
conditions (P0) and (P1) in the chain-uniqueness theorem
\cite[Theorem~2.2]{lenart2007pieri}. That theorem gives uniqueness of the
underlying chain.

Only first occurrences of first indices can be marked. Conversely, take
one admissible marking and mark every first occurrence. This does not
violate condition (1), and conditions (2) and (3) only require certain
covers to be marked; hence the new marking is admissible. It is the
unique marking with one mark for every distinct first index.
\end{proof}

Write $H_{p,k}(x)=\mathcal E_{p,k}(x;0)=\groth_{c[p,k]}(x;0)$ for the single
Grothendieck polynomial of the column Grassmannian permutation
$c[p,k]$, for $1\le p\le k$.

\begin{lemma}[Change from columns to a top block]\label{lem:columns}
With the present $\beta$-normalization,
\begin{align}
H_{p,k}(x)
 &=\sum_{j=p}^k \binom{j-1}{p-1}\beta^{j-p}
       e_j(x_1,\ldots,x_k),\label{eq:column-expansion}\\
\prod_{i=1}^k(x_i+t)
 &=t^k+\sum_{p=1}^k t^{k-p}(1-\beta t)^{p-1}H_{p,k}(x).
 \label{eq:block-columns}
\end{align}
\end{lemma}

\begin{proof}
In the set-valued tableau formula for a column \cite{buch2002LRgrass}, a tableau
with $j$ entries uses $j$ distinct values in increasing order. Distributing
them among $p$ nonempty cells is equivalent to choosing $p-1$ cuts in the
$j-1$ gaps. Its excess contributes $\beta^{j-p}$, which proves
\eqref{eq:column-expansion}. After substituting that expansion into the
right-hand side of \eqref{eq:block-columns}, the coefficient of $e_j$,
for $j\ge1$, is
\[
t^{k-j}\sum_{p=1}^j\binom{j-1}{p-1}
  (\beta t)^{j-p}(1-\beta t)^{p-1}=t^{k-j}.
\]
The constant term in the elementary-symmetric basis is $t^k$, proving
\eqref{eq:block-columns}.
\end{proof}

\begin{lemma}[The first nonzero power of $t$]\label{lem:single-leading}
Let $b_k(u,w;t)$ be the coefficient of $\groth_w(x)$ in
$\groth_u(x)\prod_{i=1}^k(x_i+t)$, with $y=0$. It vanishes outside
$\Supp_k(u)$, and $b_k(u,u;t)=t^k$. If $w\in\Supp_k(u)\setminus\{u\}$,
then, writing $d=d(u,w)$ and $m=m_k(u,w)$,
\[
b_k(u,w;t)\equiv
\beta^{d-m}t^{k-m}\pmod{t^{k-m+1}\mathbb Z[\beta,t]}.
\]
In particular, the support of this single-alphabet top block is exactly
$\Supp_k(u)$.
\end{lemma}

\begin{proof}
The marked-chain Pieri rule of Lenart--Sottile \cite{lenart2007pieri},
homogenized from $\beta=-1$ to our parameter $\beta$, says
\[
[\groth_w]\bigl(\groth_u H_{p,k}\bigr)
  =\beta^{d-p}N_p(u,w),
\]
where $N_p(u,w)$ counts admissible markings with $p$ marks. The exponent
is nonnegative whenever $N_p(u,w)\ne0$. Explicitly, if $\mathcal G_v$
denotes their $\beta=-1$ polynomial, then
$\groth_v(x)=(-\beta)^{-\ell(v)}\mathcal G_v(-\beta x)$;
their sign $(-1)^{d-p}$ therefore becomes $\beta^{d-p}$ after rescaling.
For a nontrivial endpoint on the
support, Lemma~\ref{lem:maximal-marking} gives
$N_p(u,w)=0$ for $p>m$ and $N_m(u,w)=1$.
Equation~\eqref{eq:block-columns} therefore gives
\[
b_k(u,w;t)=
\sum_{p=1}^m N_p(u,w)\beta^{d-p}
 t^{k-p}(1-\beta t)^{p-1}.
\]
Only $p=m$ contributes to the power $t^{k-m}$, and its coefficient is
$\beta^{d-m}$. If there is no admissible chain, every $N_p$ is zero.
A nonempty upward chain cannot return to $u$, so only the $t^k$ term
contributes on the diagonal. Finally,
$\prod_i(x_i+t)=\sum_p t^{k-p}e_p(x_1,\ldots,x_k)$ proves the support
equivalence asserted after Definition~\ref{def:support}.
\end{proof}

\subsection{Multiplicative coordinates and skew Demazure coefficients}
\label{sec:coords}

The normal-ordering construction below is a $K$-theoretic counterpart
of the skew divided differences used to express Schubert structure
constants; see \cite{notes,kirillov2007skew}. We give the coefficient
extraction and recurrence explicitly in our normalization.

Put
\[
X_i=1+\beta x_i,\qquad T_a=(1+\beta y_a)^{-1},\qquad c=1-\beta t,
\]
and define the normalized polynomials by
\[
\mathbf G_w(X;T)=\beta^{\ell(w)}
\groth_w\left(\left(\frac{X_i-1}{\beta}\right)_i;
             \left(\frac{T_a^{-1}-1}{\beta}\right)_a\right).
\]
They are independent of $\beta$: the longest-element polynomial is
$\prod_{i+j\le n}(X_iT_j^{-1}-1)$, and the defining divided difference
recursion, in these coordinates, is independent of $\beta$ as well.
Also $\mathbf G_w(T;T)=\delta_{w,e}$.

Let $s_i$ act on the $X$ variables, fixing $T$ and $c$. With the divided
difference $\partial_if=(f-s_if)/(X_i-X_{i+1})$, set
\[
\pi_i f=X_i\,\partial_if,\qquad
\bar\pi_i f=\partial_i(X_if)=(\pi_i+s_i)f
     =\frac{X_i f-X_{i+1}s_i f}{X_i-X_{i+1}}.
\]
The $\pi_i$ satisfy the braid relations and $\pi_i^2=\pi_i$. For a reduced
expression $w=s_{i_1}\cdots s_{i_r}$ write
$\pi_w=\pi_{i_1}\cdots \pi_{i_r}$; operators act on the rightmost argument
first. The Grothendieck recursion gives
\begin{equation}\label{eq:D-action}
\pi_i\mathbf G_v=
\begin{cases}
\mathbf G_{vs_i}+\mathbf G_v,&\ell(vs_i)<\ell(v),\\
0,&\ell(vs_i)>\ell(v).
\end{cases}
\end{equation}
Indeed, $\pi_i=1+\beta^{-1}\pi^\beta_i$ after the change of variables.

\begin{lemma}[Coefficient extraction]\label{lem:extraction}
For all $u,w$,
\[
\left.\pi_w\mathbf G_u(X;T)\right|_{X=T}=\delta_{w,u}.
\]
Thus applying $\pi_w$ and setting $X=T$ extracts the coefficient of
$\mathbf G_w$ in a Grothendieck-basis expansion.
\end{lemma}

\begin{proof}
Expand the action using \eqref{eq:D-action}. Diagonal vanishing leaves
only paths ending at $e$. Reverse such a path, and read
$i_1,\ldots,i_r$ in that order. At a current permutation $v$, the
reverse step is forced: it goes to $vs_i$ if $i$ is an ascent of $v$,
and stays at $v$ if $i$ is a descent. These are exactly the steps of
the Demazure product. Since $i_1,\ldots,i_r$ is a reduced word for $w$,
all its prefix steps increase length; the only possible endpoint of
the reversed path is $w$, and this path has coefficient $1$.
\end{proof}

Set $P_k(X;c)=\prod_{a=1}^k(X_a-c)$. Normal ordering defines polynomials
$A_k(u,w;X,c)$ by the operator identity
\begin{equation}\label{eq:normal-order}
\pi_w P_k=\sum_u A_k(u,w;X,c)\pi_u,
\end{equation}
where a polynomial between operators denotes multiplication by that
polynomial. Existence follows from the twisted Leibniz rule
$\pi_i(fg)=(\pi_i f)g+(s_i f)\pi_i g$ and the $0$-Hecke multiplication rules.
Uniqueness follows by expanding each $\pi_u$ in permutations: its top
permutation is $u$ with a nonzero rational coefficient, and its other
permutations are smaller in Bruhat order. The sum in
\eqref{eq:normal-order} is finite and only uses $u\le w$.
Lemma~\ref{lem:extraction} gives
\begin{equation}\label{eq:actual-coefficient}
[\mathbf G_w]\bigl(P_k\mathbf G_u\bigr)=A_k(u,w;T,c).
\end{equation}

\begin{lemma}[Simple-reflection recurrence]\label{lem:recurrence}
Suppose $w=s_i v$ and $\ell(w)=\ell(v)+1$. Then
\[
A_k(u,w)=
\begin{cases}
\pi_i A_k(u,v),&\ell(s_i u)>\ell(u),\\
\bar\pi_i A_k(u,v)+s_i A_k(s_i u,v),&\ell(s_i u)<\ell(u).
\end{cases}
\]
The initial conditions are $A_k(e,e)=P_k$ and $A_k(u,e)=0$ for $u\ne e$.
\end{lemma}

\begin{proof}
Apply $\pi_i$ to the normal-ordered expansion for $\pi_vP_k$. The twisted
Leibniz rule gives
\[
\sum_a \bigl(\pi_iA_k(a,v)\bigr)\pi_a
       +\bigl(s_iA_k(a,v)\bigr)\pi_i\pi_a.
\]
If $s_i a>a$, then $\pi_i\pi_a=\pi_{s_i a}$; otherwise $\pi_i\pi_a=\pi_a$.
Collecting the coefficient of $\pi_u$ gives the asserted recurrence.
\end{proof}

\subsection{The two-value factorization}

For positive integers $a,b$, define
\[
\Phi_{a,b}(t)=
\begin{cases}
c,&b<a,\\
t-c,&b=a,\\
t,&b>a,
\end{cases}
\qquad
Q_k(u,w;X,c)=
\prod_{a=1}^k\Phi_{a,w^{-1}(u(a))}(X_{u(a)}).
\]
Notice that $w^{-1}(u(a))$ is the final position of the value originally
in position $a$. Since $a\le k$, its three comparisons with $a$ are
exactly the alternatives $L_k$, $F_k$, and $O_k$. Consequently
\begin{equation}\label{eq:Q-product}
Q_k(u,w;X,c)=
\prod_{a\in F_k(u,w)}(X_{u(a)}-c)\,
c^{|L_k(u,w)|}\prod_{a\in O_k(u,w)}X_{u(a)}.
\end{equation}
This polynomial is nonzero for every pair $u,w$, whether or not the pair
belongs to Pieri support.

\begin{lemma}[Two adjacent values]\label{lem:two-values}
Suppose $w=s_i v$ and $\ell(w)=\ell(v)+1$. For every $u$ there is
$\mu\in\{-1,0,1\}$ such that
\[
\begin{cases}
\pi_i Q_k(u,v)=\mu Q_k(u,w),&\ell(s_i u)>\ell(u),\\
\bar\pi_i Q_k(u,v)=\mu Q_k(u,w),&\ell(s_i u)<\ell(u).
\end{cases}
\]
Moreover,
\begin{equation}\label{eq:transport}
s_i Q_k(s_i u,v)=Q_k(u,w).
\end{equation}
No Bruhat or Pieri relation between $u$ and $v$ is required, and $\mu$
depends only on $k$ and the four positions
$u^{-1}(i)$, $u^{-1}(i+1)$, $v^{-1}(i)$, $v^{-1}(i+1)$.
\end{lemma}

\begin{proof}
Put
\[
p=u^{-1}(i),\quad q=u^{-1}(i+1),\quad
r=v^{-1}(i),\quad s=v^{-1}(i+1).
\]
The hypothesis on $v$ says $r<s$, whereas $p<q$ selects $\pi_i$ and
$p>q$ selects $\bar\pi_i$. All factors except those involving $X_i,X_{i+1}$
are common to the two sides and invariant under $s_i$, so $\mu$ is
determined by the local factors below, which depend only on
$k,p,q,r,s$.
Write $A=X_i$, $B=X_{i+1}$, and let $\sigma$ exchange $A,B$.
The local operators are
\[
\pi f=\frac{A(f-\sigma f)}{A-B},
\qquad \bar\pi f=\frac{Af-B\sigma f}{A-B}.
\]
The local factor $f$ before the step has destinations $r,s$, and the
desired factor $g$ has destinations $s,r$.

If neither $p$ nor $q$ is at most $k$, then $f=g=1$, with $\pi 1=0$ and
$\bar\pi 1=1$. If $p\le k<q$, we use $\pi$ and $f$ is $c$, $A-c$, or $A$.
The first is killed; in the other two cases $\pi f=A=g$, since $s>r\ge p$.
If $q\le k<p$, we use $\bar\pi$ and $f$ is $c$, $B-c$, or $B$.
Their images are $c,-c,0$, respectively. In the first two cases
$r<s\le q$, so $g=c$.

Now suppose $p,q\le k$ and $p<q$. The complete local calculation is
\[
\begin{array}{c|c}
f&\pi f\\ \hline
c(A-c),\ B(A-c),\ cA&cA\\
c(B-c),\ A(B-c),\ cB&-cA\\
c^2,\ AB,\ (A-c)(B-c)&0
\end{array}
\]
In every nonzero row the inequalities defining $f$, together with
$p<q$ and $r<s$, imply $s>p$ and $r<q$. Thus $g=cA$.

Finally suppose $p,q\le k$ and $p>q$. The restrictions $r<s$ and $p>q$
leave just the following possibilities:
\[
\begin{array}{c|c|c}
f&\bar\pi f&g\\ \hline
c^2&c^2&c^2\\
AB&AB&AB\\
B(A-c)&AB&AB\\
c(B-c)&-c^2&c^2\\
cB&0&\text{arbitrary}
\end{array}
\]
These tables prove the first assertion. For \eqref{eq:transport}, the
value in position $a$ of $s_i u$ has destination
$v^{-1}s_i u(a)=w^{-1}u(a)$, and applying $s_i$ to the variables changes
$X_{s_i u(a)}$ back to $X_{u(a)}$.
\end{proof}

\begin{proposition}[Universal factorization]\label{prop:factorization}
For every $k,u,w$ there is an integer $M_k(u,w)$ such that
\[
A_k(u,w;X,c)=M_k(u,w)Q_k(u,w;X,c).
\]
In particular, the undetermined multiplier is independent of $X$ and $c$.
\end{proposition}

\begin{proof}
Induct on $\ell(w)$, simultaneously for all $u$. For $w=e$, use
$Q_k(e,e)=P_k$ and the initial conditions in
Lemma~\ref{lem:recurrence}. For the inductive step write $w=s_i v$ with
$\ell(v)=\ell(w)-1$. If $s_i u>u$, the recurrence and
Lemma~\ref{lem:two-values} give
\[
A_k(u,w)=\mu M_k(u,v)Q_k(u,w).
\]
If $s_i u<u$, the same lemmas and \eqref{eq:transport} give
\[
A_k(u,w)=
\bigl(\mu M_k(u,v)+M_k(s_i u,v)\bigr)Q_k(u,w).
\]
Both multipliers are integers, completing the induction.
\end{proof}

\subsection{Determining the multiplier and proving the formula}

\begin{proof}[Proof of Proposition~\ref{prop:top-pieri}]
Equations~\eqref{eq:actual-coefficient} and \eqref{eq:Q-product}, together
with Proposition~\ref{prop:factorization}, show that the coefficient of
$\groth_w$ in the desired product is
\begin{equation}\label{eq:coefficient-with-M}
M_k(u,w)\,\beta^{d-k}
\prod_{a\in F_k(u,w)}(T_{u(a)}-c)\,
c^{|L_k(u,w)|}\prod_{a\in O_k(u,w)}T_{u(a)}.
\end{equation}
Here the factor $\beta^{d-k}$ accounts for both
$P_k(X;c)=\beta^k\prod_{a\le k}(x_a+t)$ and
$\mathbf G_w=\beta^{\ell(w)}\groth_w$.

Specialize $y=0$, or equivalently $T_a=1$ for all $a$. Since
$1-c=\beta t$, \eqref{eq:coefficient-with-M} becomes
\begin{equation}\label{eq:single-with-M}
b_k(u,w;t)=
M_k(u,w)\,\beta^{d-m_k(u,w)}
t^{k-m_k(u,w)}(1-\beta t)^{|L_k(u,w)|}.
\end{equation}
The displayed factor multiplying $M_k(u,w)$ is a nonzero polynomial
in $t$ over $\mathbb Q(\beta)$. If $w\notin\Supp_k(u)$,
Lemma~\ref{lem:single-leading} therefore implies $M_k(u,w)=0$.
For $w=u$, that lemma gives $M_k(u,u)=1$.
For a nontrivial endpoint on the support, compare the coefficient of
$t^{k-m_k(u,w)}$ in \eqref{eq:single-with-M} with
Lemma~\ref{lem:single-leading}. It is $\beta^{d-m_k(u,w)}$ in both
expressions precisely when $M_k(u,w)=1$. Thus
\[
M_k(u,w)=
\begin{cases}
1,&w\in\Supp_k(u),\\
0,&w\notin\Supp_k(u).
\end{cases}
\]

It remains to undo the change of variables. For each fixed position,
\[
T_{u(a)}-c
=\beta\left(t-\frac{y_{u(a)}}{1+\beta y_{u(a)}}\right).
\]
There are $|F_k(u,w)|=k-m_k(u,w)$ such factors. Substitution into
\eqref{eq:coefficient-with-M} gives exactly
\eqref{eq:top-pieri-coeff}. The identity
$(-\beta)(-1/\beta+t)=1-\beta t$ converts this product into
$\rho_k(u,w)\prod_{Y\in\mathcal Y_k(u,w)}(Y+t)$.

Finally, the support is finite by Lemma~\ref{lem:single-leading}, and
$d\ge m_k(u,w)$ there by Lemma~\ref{lem:maximal-marking}.
All coefficients therefore belong to $R[t]$, without $\beta^{-1}$.
The equality proved after inverting $\beta$ descends to $R[t,x]$,
since $R[t,x]$ embeds in its localization. This also justifies
specialization at $\beta=0$.
\end{proof}

In normalized coordinates, the proof shows that
\begin{equation}\label{eq:normalized-top}
P_k(X;c)\,\mathbf G_u(X;T)
=\sum_{w\in\Supp_k(u)}Q_k(u,w;T,c)\,\mathbf G_w(X;T),
\end{equation}
an identity of polynomials in $c$, with $Q_k$ given by
\eqref{eq:Q-product}.

\subsection{Divided differences in the third alphabet}
\label{sec:factorial}

Let $A=(A_1,A_2,\ldots)$ be an alphabet of invertible variables, such as
$T$. Let $s^A_i$ exchange $A_i$ and $A_{i+1}$, fixing all other variables,
and put $\partial^A_if=(f-s^A_if)/(A_i-A_{i+1})$,
\[
\pi^A_if=A_i\,\partial^A_if,\qquad
\bar\pi^A_if=\partial^A_i(A_if)=(\pi^A_i+s^A_i)f .
\]
These operators are linear over functions invariant under $s^A_i$. In
particular, they commute with the $\pi_j$, and they act on expansions in
the basis $\{\mathbf G_w(X;T)\}$ through the coefficients when $A\ne T$.
As for $\pi_i$ and $\bar\pi_i$, one checks directly that
\[
\bar\pi^A_i(fg)=(\pi^A_if)\,g+(s^A_if)\,\bar\pi^A_ig,\qquad
s^A_i\bar\pi^A_i=\bar\pi^A_i .
\]

\begin{lemma}[Left action]\label{lem:left-action}
For $w\in S_\infty$ and $i\ge1$,
\[
\bar\pi^A_i\mathbf G_w(X;A)=
\begin{cases}
\mathbf G_w(X;A),&\ell(s_iw)>\ell(w),\\
-\mathbf G_{s_iw}(X;A),&\ell(s_iw)<\ell(w).
\end{cases}
\]
\end{lemma}

\begin{proof}
Write $\mathbf G_w$ for $\mathbf G_w(X;A)$. Choose $n$ with $w\in S_n$
and $i<n$, and argue by downward induction on $\ell(w)$ in $S_n$.

For $w=w_0$, put $m=n-i$. The factors of
$\mathbf G_{w_0}=\prod_{a+b\le n}(X_aA_b^{-1}-1)$ involving $A_i$ or
$A_{i+1}$ are $(X_mA_i^{-1}-1)$ and the products
$(X_aA_i^{-1}-1)(X_aA_{i+1}^{-1}-1)$ for $a<m$. Thus
$\mathbf G_{w_0}=(X_mA_i^{-1}-1)S$, where $S$ is symmetric in
$A_i,A_{i+1}$ and also in $X_m,X_{m+1}$. Direct computation gives
$\bar\pi^A_i(X_mA_i^{-1}-1)=-1$ and $(\pi_m-1)(X_mA_i^{-1}-1)=1$. Hence
$\bar\pi^A_i\mathbf G_{w_0}=-S$, and by \eqref{eq:D-action},
$S=(\pi_m-1)\mathbf G_{w_0}=\mathbf G_{w_0s_m}=\mathbf G_{s_iw_0}$.

If $w\ne w_0$, choose $j<n$ with $v=ws_j>w$, so that
$\mathbf G_w=(\pi_j-1)\mathbf G_v$ by \eqref{eq:D-action}, and
$\bar\pi^A_i\mathbf G_w=(\pi_j-1)\bar\pi^A_i\mathbf G_v$. Exactly one of the following
occurs.
\begin{enumerate}
\item[(a)] $s_iv>v$. Then $v\ne s_iw$, so $s_j$ does not exchange the
positions of $i$ and $i+1$, and $s_iw>w$. Here
$\bar\pi^A_i\mathbf G_w=(\pi_j-1)\mathbf G_v=\mathbf G_w$.
\item[(b)] $s_iv<v$ and $(v(j),v(j+1))=(i+1,i)$. Then $s_iv=w<v=s_iw$,
and $\bar\pi^A_i\mathbf G_w=-(\pi_j-1)\mathbf G_w=\mathbf G_w$, since
$\pi_j\mathbf G_w=0$.
\item[(c)] $s_iv<v$ otherwise. Then $s_ivs_j=s_iw<s_iv$ and $s_iw<w$, so
$\bar\pi^A_i\mathbf G_w=-(\pi_j-1)\mathbf G_{s_iv}=-\mathbf G_{s_iw}$.\qedhere
\end{enumerate}
\end{proof}

Now let $Z_j=(1+\beta z_j)^{-1}$, so that $\mathbf G_w(X;Z)$ is the
normalization of $\groth_w(x;z)$. In particular,
$\mathbf G_{c[p,k]}(X;Z)=\beta^p\mathcal E_{p,k}(x;z)$. For $1\le i\le k-p$,
\[
c[k-i,k]=s_i\,c[k-i+1,k],\qquad \ell(c[k-i,k])<\ell(c[k-i+1,k]),
\]
so Lemma~\ref{lem:left-action} for the alphabet $Z$ gives
\begin{equation}\label{eq:E-from-top}
\mathbf G_{c[p,k]}(X;Z)
=(-\bar\pi^Z_{k-p})\cdots(-\bar\pi^Z_2)(-\bar\pi^Z_1)\,\mathbf G_{c[k,k]}(X;Z).
\end{equation}

\begin{lemma}[Iterated operators]\label{lem:iterated-J}
Put $\zeta_j=Z_j^{-1}$, and let $g(\zeta)$ be a Laurent polynomial in one
variable with coefficients independent of $Z$. For $r\ge0$,
\[
(-\bar\pi^Z_r)\cdots(-\bar\pi^Z_1)\,g(\zeta_1)
=\zeta_1\cdots\zeta_{r+1}\,
\partial^\zeta_r\cdots\partial^\zeta_1
\left(\frac{g(\zeta_1)}{\zeta_1}\right),
\]
where $\partial^\zeta_i$ acts in the $\zeta$-alphabet and both operator
products are the identity when $r=0$.
\end{lemma}

\begin{proof}
In terms of $\zeta$, $\pi^Z_if=\zeta_{i+1}(f-s^Z_if)/(\zeta_{i+1}-\zeta_i)$,
so
\[
-\bar\pi^Z_if=\frac{\zeta_i\,s^Z_if-\zeta_{i+1}f}{\zeta_{i+1}-\zeta_i}
=\zeta_i\zeta_{i+1}\,\partial^\zeta_i\left(\frac{f}{\zeta_i}\right).
\]
The case $r=0$ is clear. Since $\partial^\zeta_i$ commutes with
multiplication by $\zeta_1\cdots\zeta_{i-1}$, induction gives the claim.
\end{proof}

For the proof, let $u,w\in S_\infty$ and $k\ge1$, and put
\begin{align*}
\varphi_{u,w}(s)&=(1+\beta s)^{|O_k(u,w)|-1}
\prod_{i\in F_k(u,w)}\bigl(s-y_{u(i)}\bigr),\\
\Psi^{(r)}_{u,w}(z)&=\prod_{j=1}^{r+1}(1+\beta z_j)\,
\partial^z_r\cdots\partial^z_1\varphi_{u,w}(z_1).
\end{align*}

\begin{proposition}[Lattice-path form of the divided differences]
\label{prop:positive-pieri-weights}
For $u,w\in S_\infty$, $k\ge1$, and $0\le r\le k$,
\[
\prod_{i\in F_k(u,w)\cup O_k(u,w)}\frac{1}{1+\beta y_{u(i)}}\,
\Psi^{(r)}_{u,w}(z)=W^{(r)}_{u,w}(y,z).
\]
\end{proposition}

\begin{proof}
For a rational function $f(s)$ define
\[
H_r(f)=\prod_{j=1}^{r+1}(1+\beta z_j)\,
\partial^z_r\cdots\partial^z_1f(z_1)
\quad(r\ge0),\qquad H_{-1}(f)=0.
\]
Set
$A_a(s)=(s-y_a)/(1+\beta y_a)$ and
$B_a(s)=(1+\beta s)/(1+\beta y_a)$.
The divided-difference product rule \cite[Sections~1 and~4]{deboor2005divided},
with the linear factor evaluated at $z_{r+1}$, gives
\begin{align}
H_r(A_af)&=R_{r+1,a}H_r(f)+U_{r+1,a}H_{r-1}(f),
\label{eq:positive-newton-A}\\
H_r(B_af)&=U_{r+1,a}H_r(f)+\beta U_{r+1,a}H_{r-1}(f),
\label{eq:positive-newton-B}
\end{align}
where $H_{r-1}$ uses the first $r$ variables; these include $r=0$. For
$i\in F_k(u,w)$, respectively $i\in O_k(u,w)$, the two multipliers are
$\sigma_{r+1}(i)$ and $\delta_{r+1}(i)$ with $a=u(i)$. Writing
$F=F_k(u,w)$ and $O=O_k(u,w)$, the left side of the claim is
\[
H_r\left(\frac{\prod_{i\in F}A_{u(i)}(s)
                     \prod_{i\in O}B_{u(i)}(s)}{1+\beta s}\right).
\]

First suppose $O\ne\varnothing$, and let $i_0$ and $\pi$ be as in (a).
Since $B_{u(i_0)}(s)/(1+\beta s)=(1+\beta y_{u(i_0)})^{-1}$ is constant,
its $H_0$ is $U_{1,u(i_0)}$ and its $H_{r'}$ vanishes for $r'>0$.
Expand the remaining factors in the order $\pi_1,\pi_2,\ldots$ by
\eqref{eq:positive-newton-A} and \eqref{eq:positive-newton-B}. Each
factor either keeps the current index $r'$, with weight
$\sigma_{r'+1}$, or lowers it by one, with weight $\delta_{r'+1}$.
Only the expansions ending at index $0$ survive, that is, those with
exactly $r$ lowering steps. This is (a).

If $O=\varnothing$, every value $u(i)$ with $i\le k$ occurs in a position
at most $i$ of $w$. These $k$ distinct positions must be $1,\ldots,k$,
so their sum forces each to equal $i$. Thus $F=\{1,\ldots,k\}$ and
$L_k(u,w)=\varnothing$. Put
\[
f_h(s)=\frac{\prod_{i=1}^h A_{u(i)}(s)}{1+\beta s}
\qquad(0\le h\le k).
\]
The boundary value is $H_h(f_h)=1$. For $h=0$ this is immediate.
For $h\ge1$, division by $1+\beta s$ after inverting $\beta$ gives
\[
f_h(s)=P_{h-1}(s)+\frac{(-\beta)^{-h}}{1+\beta s},
\qquad \deg P_{h-1}\le h-1.
\]
The operator $\partial^z_h\cdots\partial^z_1$ kills $P_{h-1}(z_1)$, while
$H_h((1+\beta s)^{-1})=(-\beta)^h$, proving the boundary value.
For $0\le r'<h$, \eqref{eq:positive-newton-A} gives
\[
H_{r'}(f_h)=R_{r'+1,u(h)}H_{r'}(f_{h-1})
        +U_{r'+1,u(h)}H_{r'-1}(f_{h-1}).
\]
Expand $H_r(f_k)$ by this recurrence, removing $u(k),u(k-1),\ldots$ in
turn, and stop at the boundary $r'=h$. A stay lowers $h-r'$ by one and
a drop preserves it. Thus an expansion stops exactly at its $(k-r)$th
stay, and expansions reaching $H_{-1}$ never stop and contribute zero.
This is (b).
\end{proof}

\begin{proof}[Proof of Theorem~\ref{thm:factorial-pieri}]
Adjoin the $Z_j^{\pm1}$ to the coefficients. Specialize
\eqref{eq:normalized-top} at $c=Z_1$. Since
$\mathbf G_{c[k,k]}(X;Z)=\prod_{a\le k}(X_aZ_1^{-1}-1)=Z_1^{-k}P_k(X;Z_1)$
and $k=|F_k|+|L_k|+|O_k|$, \eqref{eq:Q-product} gives
\[
\mathbf G_{c[k,k]}(X;Z)\,\mathbf G_u(X;T)
=\sum_{w\in\Supp_k(u)}g_{u,w}(\zeta_1)\,\mathbf G_w(X;T),
\qquad
g_{u,w}(\zeta)=\prod_{a\in F_k(u,w)}(T_{u(a)}\zeta-1)
\prod_{a\in O_k(u,w)}T_{u(a)}\zeta .
\]
Put $r=k-p$ and apply $(-\bar\pi^Z_r)\cdots(-\bar\pi^Z_1)$. These operators are linear
over functions not involving $Z$, such as $\mathbf G_u(X;T)$ and
$\mathbf G_w(X;T)$. By \eqref{eq:E-from-top} and
Lemma~\ref{lem:iterated-J},
\[
\mathbf G_{c[p,k]}(X;Z)\,\mathbf G_u(X;T)
=\sum_{w\in\Supp_k(u)}
\zeta_1\cdots\zeta_{r+1}\,
\partial^\zeta_r\cdots\partial^\zeta_1
\left(\frac{g_{u,w}(\zeta_1)}{\zeta_1}\right)
\mathbf G_w(X;T).
\]

Now return to the original variables. Write $\zeta=1+\beta s$, so that
$\zeta_j=1+\beta z_j$. Since $T_a\zeta-1=\beta(s-y_a)/(1+\beta y_a)$ and
$T_a\zeta=(1+\beta s)/(1+\beta y_a)$,
\[
\frac{g_{u,w}(\zeta)}{\zeta}
=\beta^{|F_k(u,w)|}
\prod_{a\in F_k(u,w)\cup O_k(u,w)}\frac{1}{1+\beta y_{u(a)}}\;
\varphi_{u,w}(s).
\]
Under this change of variables, $\partial^\zeta_i=\beta^{-1}\partial^z_i$.
Hence the coefficient of $\mathbf G_w(X;T)$ is
\[
\beta^{|F_k(u,w)|-r}
\prod_{a\in F_k(u,w)\cup O_k(u,w)}\frac{1}{1+\beta y_{u(a)}}\;
\Psi^{(r)}_{u,w}(z)
=\beta^{|F_k(u,w)|-r}\,W^{(r)}_{u,w}(y,z)
\]
by Proposition~\ref{prop:positive-pieri-weights}.
Divide by $\beta^{p+\ell(u)}$ and use
$\mathbf G_w(X;T)=\beta^{\ell(w)}\groth_w(x;y)$. The resulting power of
$\beta$ is $d(u,w)-p+|F_k(u,w)|-r=d(u,w)-m_k(u,w)$, which proves
\eqref{eq:factorial-pieri} after inverting $\beta$.

By definition $W^{(r)}_{u,w}\in R[z]$. On the support,
$d(u,w)\ge m_k(u,w)$ by Lemma~\ref{lem:maximal-marking}, and
$d(u,u)=m_k(u,u)=0$. Thus every coefficient lies in $R[z]$, and the
identity descends from the localization at $\beta$.
\end{proof}

\subsection{Triple positivity}\label{sec:triple-positivity}

With $R_{ja}$ as in Subsection~\ref{sec:statements}, let
\[
\mathcal S_\beta(y,z)=\mathbb Z_{\ge0}[\beta][R_{ja}:j,a\ge1]
\subset R[z]
\]
denote the subsemiring generated by $\beta$ and the $R_{ja}$; it contains
$U_{ja}=1+\beta R_{ja}$.
Membership means that a finite expression with nonnegative integer
coefficients exists; the generators need not be algebraically independent.
In our conventions, the conjecture of Gao and Xiong
\cite[Conjecture~2.12]{gao2025grahampositivitytripleschubert}
asserts that every coefficient
in $\groth_u(x;y)\groth_v(x;z)$, expanded in the basis
$\{\groth_w(x;y)\}$, belongs to $\mathcal S_\beta(y,z)$.
Indeed, their double Grothendieck polynomial with coefficient alphabet
$a$ is $\groth_w(x;\overline a)$. Exchange their two input factors and
take their first and basis alphabets to be $\overline z$ and
$\overline y$, respectively. Their generators become
\[
\frac{\overline{y_a}-\overline{z_j}}{1+\beta\overline{z_j}}
=\frac{z_j-y_a}{1+\beta y_a}=R_{ja}.
\]

\begin{corollary}[Gao--Xiong positivity for Pieri products]
\label{cor:triple-pieri-positive}
For every $u\in S_\infty$ and $0\le p\le k$, all coefficients in
Theorem~\ref{thm:factorial-pieri} belong to $\mathcal S_\beta(y,z)$.
Thus Gao and Xiong's conjecture holds when the factor with the
independent coefficient alphabet is $\mathcal E_{p,k}(x;z)$.
\end{corollary}

\begin{proof}
The coefficient of $\groth_w(x;y)$ on the support is
$\beta^{d(u,w)-m_k(u,w)}W^{(k-p)}_{u,w}$. By definition,
$W^{(k-p)}_{u,w}$ is a sum of products of $\beta$, the $R_{ja}$, and the
$U_{ja}$, and Lemma~\ref{lem:maximal-marking} gives
$d(u,w)-m_k(u,w)\ge0$.
Coefficients outside the support are zero.
\end{proof}

\section{The quantum Pieri formula}\label{sec:quantum}

This section proves a quantum analogue of
Theorem~\ref{thm:factorial-pieri}. As in the classical case, the main
step is the top block (Theorem~\ref{thm:quantum-top}), and the general
case follows by divided differences in $z$.
The proof of the top-block formula has three steps. First, specialize to
$y=0$ and use the quantum Pieri rule of Naito and Sagaki
\cite{naito2024pieri}; cyclic rotation identifies its chains with the
classical Bruhat chains. Next, lift this specialization to independent
equivariant variables using a recurrence in those variables and a
rigidity lemma. Finally, apply divided differences in $z$ to obtain the
full factorial formula. We use Lenart and Maeno's quantization map
\cite{lenart2006quantum}; only the $x$ variables are quantized.

\subsection{Quantization and the statement}

We keep the multiplicative coordinates $X_i$, $T_a$, $c$ of
Subsection~\ref{sec:coords}, and introduce quantum parameters
$\tilde q_1,\tilde q_2,\ldots$. Put
\[
\mathcal R=\mathbb Z[c][T_1^{\pm1},T_2^{\pm1},\ldots],\qquad
\Lambda=\mathcal R[[\tilde q_1,\tilde q_2,\ldots]],\qquad
\Lambda_1=\mathbb Z[c][[\tilde q_1,\tilde q_2,\ldots]],
\]
so that setting every $T_a=1$ maps $\Lambda$ onto $\Lambda_1$. For $n\ge1$,
let $\mathcal V_n$ be the $\mathbb Z$-span of the monomials $X^\alpha$ with
$\alpha_i\le n-i$ for all $i$. The standard elementary monomials
\[
\prod_{j=1}^{n-1}e_{r_j}(X_1,\ldots,X_j),\qquad 0\le r_j\le j,
\]
form a $\mathbb Z$-basis of $\mathcal V_n$
\cite[Proposition~2.7]{lenart2006quantum}. For $0\le r\le j$ put
\[
\widehat e^{\,j}_r=
\sum_{\substack{I\subseteq\{1,\ldots,j\}\\|I|=r}}
\ \prod_{a\in I}X_a\prod_{\substack{a\in I\\a+1\notin I}}(1-\tilde q_a),
\]
and let $\mathcal Q$ be the $\Lambda$-linear map on
$\Lambda\otimes\mathcal V_n$ defined by
\[
\mathcal Q\Bigl(\prod_{j=1}^{n-1}e_{r_j}(X_1,\ldots,X_j)\Bigr)
=\prod_{j=1}^{n-1}\widehat e^{\,j}_{r_j}.
\]
Since $\widehat e^{\,n}_0=1$, these maps are compatible with the inclusions
$\mathcal V_n\subset\mathcal V_{n+1}$. The variable $X_a$ occurs only in
the factors with $j\ge a$, each time with degree at most one, so
$\mathcal Q$ maps $\Lambda\otimes\mathcal V_n$ to itself. Modulo the ideal
generated by the $\tilde q_j$, $\mathcal Q$ is the identity.

Let $\sigma$ be the ring isomorphism
$\mathbb Z[Q_1,Q_2,\ldots][x_1,x_2,\ldots]\to
\mathbb Z[\tilde q_1,\tilde q_2,\ldots][X_1,X_2,\ldots]$ with
$\sigma(x_i)=1-X_i$ and $\sigma(Q_j)=\tilde q_j$. It maps the module
$L_n$ of \cite{lenart2006quantum} onto $\mathcal V_n$, and maps their
polynomials $f^j_r=e_r(1-x_1,\ldots,1-x_j)$ and $F^j_r$ to
$e_r(X_1,\ldots,X_j)$ and $\widehat e^{\,j}_r$. By
\cite[Proposition~3.16]{lenart2006quantum}, their quantization map
$\widehat Q$ sends $\prod_jf^j_{r_j}$ to $\prod_jF^j_{r_j}$. Hence
\begin{equation}\label{eq:sigma-quantization}
\sigma\circ\widehat Q=\mathcal Q\circ\sigma .
\end{equation}
The quantum Grothendieck polynomial is
$\mathfrak G^Q_w=\widehat Q(\mathfrak G_w)$
\cite[Definition~3.18]{lenart2006quantum}, where $\mathfrak G_w$ is the
Grothendieck polynomial of Lascoux and Sch\"utzenberger. We follow
\cite{naito2024pieri} in writing $Q_j$ for the quantum parameters.

\begin{lemma}[Quantized bases]\label{lem:quantization}
Let $n\ge1$.
\begin{enumerate}
\item For $w\in S_n$, $\mathbf G_w(X;T)\in\mathcal R\otimes\mathcal V_n$,
and $\{\mathbf G_w\}_{w\in S_n}$ is an $\mathcal R$-basis of
$\mathcal R\otimes\mathcal V_n$. Likewise, $\{\mathbf G_w(X;1)\}_{w\in S_n}$
is a $\mathbb Z[c]$-basis of $\mathbb Z[c]\otimes\mathcal V_n$.
\item Put $\mathbf G^q_w=\mathcal Q(\mathbf G_w)$. Then
$\{\mathbf G^q_w\}_{w\in S_n}$ is a $\Lambda$-basis of
$\Lambda\otimes\mathcal V_n$, and $\{\mathbf G^q_w(X;1)\}_{w\in S_n}$ is a
$\Lambda_1$-basis of $\Lambda_1\otimes\mathcal V_n$.
\item $\mathbf G^q_w(X;1)=(-1)^{\ell(w)}\sigma(\mathfrak G^Q_w)$.
\end{enumerate}
\end{lemma}

\begin{proof}
For (1), the longest-element polynomial
$\prod_{i+j\le n}(X_iT_j^{-1}-1)$ has degree $n-i$ in $X_i$, so it lies in
$\mathcal R\otimes\mathcal V_n$. The operator $\pi_j$ is linear over
polynomials invariant under $s_j$. If $a\le n-j$ and $b\le n-j-1$, a
direct computation shows that $\pi_j(X_j^aX_{j+1}^b)$ is a combination of
monomials $X_j^{a'}X_{j+1}^{b'}$ with $a'\le\max(a,b)$ and
$b'\le\max(a,b)-1$. Hence $\pi_j$ preserves $\mathcal R\otimes\mathcal V_n$
for $j\le n-1$. Since $\mathbf G_{vs_j}=(\pi_j-1)\mathbf G_v$ when
$\ell(vs_j)<\ell(v)$ by \eqref{eq:D-action}, downward induction gives
$\mathbf G_w\in\mathcal R\otimes\mathcal V_n$. The $\mathcal R$-linear
functionals $\varphi_v(f)=(\pi_vf)|_{X=T}$, $v\in S_n$, satisfy
$\varphi_v(\mathbf G_w)=\delta_{v,w}$ by Lemma~\ref{lem:extraction}. Let
$g$ be the matrix of coefficients of the $\mathbf G_w$ in the $n!$
monomials spanning $\mathcal V_n$, and let $\Phi$ be the matrix of the
values $\varphi_v(X^\alpha)$. Then $g\Phi^{\mathsf T}=1$. These are square
matrices over a commutative ring, so $g$ is invertible. Setting $T=1$
preserves $g\Phi^{\mathsf T}=1$, which gives the second statement.

For (2), the matrix of $\mathcal Q$ in the standard elementary monomials
is $1+N$, where every entry of $N$ lies in the ideal generated by the
$\tilde q_j$. Its determinant is therefore a unit in
$\mathbb Z[[\tilde q_1,\tilde q_2,\ldots]]$, so $\mathcal Q$ is an automorphism of
$\Lambda\otimes\mathcal V_n$ and of $\Lambda_1\otimes\mathcal V_n$. By (1)
and base change, it carries a basis to a basis. Since $\mathcal Q$ is
linear over $\mathcal R$, it commutes with setting $T=1$.

For (3), the proof of Lemma~\ref{lem:single-leading} gives
$\groth_w(x;0)=(-\beta)^{-\ell(w)}\mathfrak G_w(-\beta x)$, which becomes
$\mathbf G_w(X;1)=(-1)^{\ell(w)}\sigma(\mathfrak G_w)$ after substituting
$x=(X-1)/\beta$. Apply $\mathcal Q$ and use
\eqref{eq:sigma-quantization}.
\end{proof}

Since $\prod_{a=1}^k(X_a-c)=\sum_{r=0}^k(-c)^{k-r}e_r(X_1,\ldots,X_k)$,
\begin{equation}\label{eq:quantum-block}
\mathcal P_k:=\mathcal Q(P_k)
=\sum_{r=0}^k(-c)^{k-r}\,\widehat e^{\,k}_r.
\end{equation}
For example, $\mathcal P_1=X_1(1-\tilde q_1)-c$. Also,
$\mathbf G^q_w$ is independent of $n$ for $w\in S_n$, by stability of
$\mathbf G_w$ and of $\mathcal Q$.

We use the type $A$ quantum Bruhat graph, originating in
\cite[Sections~4 and~6]{brenti1999mixed}, with the conventions of
\cite[Definition~2.1]{naito2024pieri}. On $S_\infty$ it has an edge
$v\to vt_{ab}$, for $a<b$, when either
$\ell(vt_{ab})=\ell(v)+1$ (a \emph{Bruhat edge}) or
$\ell(vt_{ab})=\ell(v)-2(b-a)+1$ (a \emph{quantum edge}). A quantum edge
has weight $\tilde q_a\tilde q_{a+1}\cdots\tilde q_{b-1}$, and a Bruhat
edge has weight $1$. Recall the order $\prec$ on labels from the proof of
Lemma~\ref{lem:maximal-marking}.

\begin{definition}[Quantum $k$-chains]\label{def:qchains}
A \emph{$k$-chain} from $u\in S_\infty$ is a path
\[
u=u_0\to u_1\to\cdots\to u_r,\qquad u_j=u_{j-1}t_{a_jb_j},
\]
in the quantum Bruhat graph such that
\begin{enumerate}
\item[(P0)] $a_j\le k<b_j$ for all $j$, and the labels $(a_j,b_j)$ are
pairwise distinct;
\item[(P1)] $b_1\ge b_2\ge\cdots\ge b_r$;
\item[(P2)] if $a_t=a_s$ for some $t<s<r$, then
$(a_s,b_s)\prec(a_{s+1},b_{s+1})$.
\end{enumerate}
These are the $k$-Pieri chains of
\cite[Definition~2.9]{naito2024pieri}. The \emph{length} of a chain
$\gamma$ is $|\gamma|=r$. Its \emph{degree} is the vector $\eta(\gamma)$
for which $\tilde q^{\eta(\gamma)}$ is the product of the edge weights;
thus $\eta_j(\gamma)$ is the number of quantum edges $(a,b)$ with
$a\le j<b$. Write $|\eta|=\sum_j\eta_j$. Let $\Supp^q_k(u)$ be the set of
endpoints of $k$-chains from $u$. Markings of a $k$-chain are defined by
conditions (1)--(3) of Definition~\ref{def:support}, which refer only to
the labels.
\end{definition}

\begin{theorem}[Quantum top block]\label{thm:quantum-top}
Let $u\in S_\infty$ and $k\ge1$. The set $\Supp^q_k(u)$ is finite, and
each $w\in\Supp^q_k(u)$ is the endpoint of exactly one $k$-chain
$\gamma(u,w)$ from $u$. Write $\eta(u,w)=\eta(\gamma(u,w))$. Then
\begin{equation}\label{eq:quantum-top}
\mathcal P_k\,\mathbf G^q_u
=\sum_{w\in\Supp^q_k(u)}
\tilde q^{\,\eta(u,w)}\,Q_k(u,w;T,c)\,\mathbf G^q_w .
\end{equation}
\end{theorem}

In the original variables, let $\groth^q_w(x;y)$ and $\Pi^q_k(x;t)$ be
$\beta^{-\ell(w)}\mathbf G^q_w$ and $\beta^{-k}\mathcal P_k$ after the
substitution
\[
X_i=1+\beta x_i,\qquad T_a=(1+\beta y_a)^{-1},\qquad c=1-\beta t,\qquad
\tilde q_j=\beta^2q_j .
\]
Equivalently, $\groth^q_w$ and $\Pi^q_k$ are obtained from $\groth_w(x;y)$
and $\prod_{a=1}^k(x_a+t)$ by applying $\mathcal Q$, extended linearly over
$\beta^{\pm1}$, and then setting $\tilde q_j=\beta^2q_j$. Explicitly,
\[
\Pi^q_k(x;t)=\beta^{-k}
\sum_{I\subseteq\{1,\ldots,k\}}(\beta t-1)^{k-|I|}
\prod_{a\in I}(1+\beta x_a)
\prod_{\substack{a\in I\\a+1\notin I}}(1-\beta^2q_a),
\]
and, for instance, $\Pi^q_1(x;t)=x_1+t-\beta q_1(1+\beta x_1)$.

\begin{corollary}[Quantum top block in the original variables]
\label{cor:quantum-original}
The polynomials satisfy
\[
\groth^q_w(x;y)\in\mathbb Z[\beta,q][x,y],
\qquad
\Pi^q_k(x;t)\in\mathbb Z[\beta,q][x,t].
\]
At $q=0$, they specialize to $\groth_w(x;y)$ and
$\prod_{a=1}^k(x_a+t)$, respectively. For $u\in S_\infty$ and $k\ge1$,
\begin{multline*}
\Pi^q_k(x;t)\,\groth^q_u(x;y)=
\sum_{w\in\Supp^q_k(u)}
q^{\eta(u,w)}\beta^{\,|\gamma(u,w)|-m_k(u,w)}
\prod_{i\in F_k(u,w)}\left(t-\frac{y_{u(i)}}{1+\beta y_{u(i)}}\right)\\
\cdot(1-\beta t)^{|L_k(u,w)|}
\prod_{i\in O_k(u,w)}\frac{1}{1+\beta y_{u(i)}}\;
\groth^q_w(x;y),
\end{multline*}
where $|\gamma(u,w)|=\ell(w)-\ell(u)+2|\eta(u,w)|\ge m_k(u,w)$.
\end{corollary}

For $0\le p\le k$, define the quantization $\mathcal E^q_{p,k}(x;z)$ of the
one-column factorial Grothendieck polynomial $\mathcal E_{p,k}(x;z)$ by applying
$\mathcal Q$ in the $x$ variables,
extended linearly over $\beta^{\pm1}$ and $z$, and then setting
$\tilde q_j=\beta^2q_j$. Equivalently, $\mathcal E^q_{p,k}(x;z)=\groth^q_{c[p,k]}(x;z)$, where
$\groth^q_w(x;z)$ is defined as above with $z$ in place of $y$. As in the
classical case, $\mathcal E^q_{0,k}=1$ and
$\mathcal E^q_{k,k}(x;z)=(1+\beta z_1)^k\,\Pi^q_k(x;t)$ with
$t=z_1/(1+\beta z_1)$.

\begin{theorem}[Quantum triple $K$-theoretic Pieri formula]
\label{thm:quantum-factorial}
The polynomials $\mathcal E^q_{p,k}(x;z)$ have coefficients in
$\mathbb Z[\beta,q,z]$, and they specialize at $q=0$ to $\mathcal E_{p,k}(x;z)$.
For $u\in S_\infty$ and $0\le p\le k$, we have
\begin{multline*}
\mathcal E^q_{p,k}(x;z)\,\groth^q_u(x;y)=
\sum_{w\in\Supp^q_k(u)}
q^{\eta(u,w)}\beta^{\,|\gamma(u,w)|-m_k(u,w)}\,
W^{(k-p)}_{u,w}(y,z)\,\groth^q_w(x;y),
\end{multline*}
where $W^{(k-p)}_{u,w}$ is the lattice-path weight defined before
Theorem~\ref{thm:factorial-pieri}.
\end{theorem}

\begin{remark}
The quantization of the one-column factorial Grothendieck polynomials
is compatible with their construction from the top block. The map $\mathcal Q$ is linear
over the coefficients, including $z$, while the operators $\bar\pi^Z_i$ of
Subsection~\ref{sec:factorial} act only through the coefficients. Hence
$\mathcal Q$ commutes with the $\bar\pi^Z_i$. By \eqref{eq:E-from-top},
$\mathcal E^q_{p,k}$ is therefore obtained from the quantum top block
$\mathcal E^q_{k,k}$ by the same divided differences in $z$ that produce
$\mathcal E_{p,k}$ from $\mathcal E_{k,k}$. Also, $\mathcal E_{p,k}(x;z)$ is a combination of the
$e_i(x_1,\ldots,x_k)$, so $\mathcal E^q_{p,k}(x;z)$ is obtained by replacing each
$e_i(x_1,\ldots,x_k)$ with its quantization
$\mathcal Q(e_i(x_1,\ldots,x_k))$. This is shown in the proof below.
\end{remark}

\begin{remark}
At $q=0$ only chains without quantum edges survive. By
Lemma~\ref{lem:bruhat-chains} below, their endpoints form $\Supp_k(u)$,
so Theorem~\ref{thm:quantum-factorial} and
Corollary~\ref{cor:quantum-original} reduce to
Theorem~\ref{thm:factorial-pieri} and Proposition~\ref{prop:top-pieri},
respectively. At $\beta=-1$, the map $\mathcal Q$ in the
coordinates $x$ is the quantization map of \cite{lenart2006quantum}, and
$\groth_w(x;y)$ is the double Grothendieck polynomial with
$\groth_{w_0}=\prod_{i+j\le n}(x_i+y_j-x_iy_j)$. Thus
$\groth^q_w(x;y)|_{\beta=-1}$ is the quantum double Grothendieck
polynomial $\mathfrak G^Q_w(x,y)$ of
\cite[Section~4.1]{maeno2024presentation2}. Maeno, Naito, and Sagaki prove
that these polynomials represent the opposite Schubert classes in the
torus-equivariant quantum $K$-theory ring of the flag manifold.
\end{remark}

\begin{example}
Take $u=21$ and $k=1$. The $1$-chains from $u=213$ are the empty chain,
$(1,3)$, $(1,3),(1,2)$, and $(1,2)$, with endpoints $213$, $312$, $132$,
and $123$. The edge $312\to132$ and the edge $213\to123$ are quantum, each
of weight $\tilde q_1$. Theorem~\ref{thm:quantum-top} gives
\[
\mathcal P_1\mathbf G^q_{21}=(T_2-c)\,\mathbf G^q_{21}
+T_2\bigl(\mathbf G^q_{312}+\tilde q_1\mathbf G^q_{132}+\tilde q_1\bigr),
\]
and Corollary~\ref{cor:quantum-original} gives
\[
\bigl(x_1+t-\beta q_1(1+\beta x_1)\bigr)\groth^q_{21}
=(t+\overline{y_2})\,\groth^q_{21}
+\frac{1}{1+\beta y_2}\bigl(\groth^q_{312}+\beta q_1\,\groth^q_{132}+q_1\bigr).
\]
\end{example}

\subsection{Chains and cyclic rotation}

For $u\in S_\infty$ let $\nu(u)$ be its largest moved position, with
$\nu(e)=0$. We use the edge criterion
\cite[Lemma~2.2]{naito2024pieri}: $v\to vt_{ab}$ is a Bruhat edge if and
only if $v(a)<v(b)$ and no $v(c)$ with $a<c<b$ lies in $[v(a),v(b)]$; it
is a quantum edge if and only if $v(a)>v(b)$ and every $v(c)$ with
$a<c<b$ lies in $[v(b),v(a)]$.

\begin{lemma}[Rank]\label{lem:rank}
If $n\ge\max(\nu(u),k)+1$, every label $(a,b)$ of every $k$-chain from
$u$ has $b\le n$. In particular, all its vertices lie in $S_n$.
\end{lemma}

\begin{proof}
By (P1) it suffices to treat the first label $(a,b)$. If $b>n$, then
$b-1\ge n>\nu(u)$ and $a\le k<b-1$. Since $u$ fixes every position at
least $n$, it maps $\{1,\ldots,n-1\}$ to itself, so
$u(a)<u(b-1)=b-1<b=u(b)$. Thus neither criterion holds.
\end{proof}

For $v\in S_n$ and distinct $x,y\in\{1,\ldots,n\}$, let $(x,y)^\circ$ be
the set of values strictly between $x$ and $y$ when counting upward from
$x$ cyclically modulo $n$. For $t\in\mathbb Z$, let $\kappa_t$ be the
permutation of $\{1,\ldots,n\}$ with $\kappa_t(x)\equiv x-t\pmod n$, acting
on $S_n$ by $v\mapsto\kappa_t\circ v$. Write $x<_ty$ when
$\kappa_t(x)<\kappa_t(y)$. Thus
$t+1<_t\cdots<_tn<_t1<_t\cdots<_tt$ for $0\le t<n$, and
$\kappa_{t+1}=\kappa_1\kappa_t$.

\begin{lemma}[Arcs]\label{lem:arc}
Let $v\in S_n$ and $1\le a<b\le n$. Then $v\to vt_{ab}$ is an edge if and
only if no $v(c)$ with $a<c<b$ lies in $(v(a),v(b))^\circ$, and it is a
Bruhat edge exactly when $v(a)<v(b)$. Consequently $v\to vt_{ab}$ is an
edge if and only if $\kappa_tv\to\kappa_tvt_{ab}$ is, and the latter is a
Bruhat edge exactly when $v(a)<_tv(b)$.
\end{lemma}

\begin{proof}
If $v(a)<v(b)$, the arc is the open interval between them. If
$v(a)>v(b)$, the arc is the complement of $[v(b),v(a)]$, and $v(c)$ is
never an endpoint. This is the edge criterion. The map $\kappa_t$ rotates
the cyclic order, so
$\kappa_t\bigl((x,y)^\circ\bigr)=(\kappa_tx,\kappa_ty)^\circ$, and
$\kappa_t(vt_{ab})=(\kappa_tv)t_{ab}$.
\end{proof}

\begin{lemma}[Bruhat chains]\label{lem:bruhat-chains}
The $k$-chains from $u$ consisting of Bruhat edges are exactly the chains
of Definition~\ref{def:support} that admit a marking. Every $k$-chain,
Bruhat or not, admits a marking. If $w'\in\Supp_k(u')\setminus\{u'\}$,
then $N_p(u',w')$ is the number of markings of the unique Bruhat
$k$-chain from $u'$ to $w'$ with $p$ marks.
\end{lemma}

\begin{proof}
Conditions (1)--(3) of Definition~\ref{def:support} are conditions
(1)--(3) of \cite[Definition~2.11]{naito2024pieri}, with (2) in
contrapositive form. Let $\gamma$ be a chain of Bruhat edges with labels
satisfying $a_j\le k<b_j$ and (P1).

Its labels are automatically distinct. A Bruhat step with second index
$b$ strictly decreases the value in position $b$, and a step with first
index $a\le k$ strictly increases the value in position $a$. Suppose
$(a,b)$ occurs at steps $t<s$. By (P1), every step between them also has
second index $b$. After step $t$, position $a$ holds the old value at $b$
and position $b$ holds the old value at $a$, which is smaller. Hence
immediately before step $s$ the value in position $a$ exceeds the value
in position $b$, and step $s$ is not a Bruhat step.

If $\gamma$ admits a marking and $a_t=a_s$ with $t<s<r$, condition (1)
leaves cover $s$ unmarked, and condition (2) then forces
$(a_s,b_s)\prec(a_{s+1},b_{s+1})$. This is (P2).

Conversely, for any $k$-chain, mark the first occurrence of each first
index. Condition (1) holds. An unmarked cover $s<r$ repeats an earlier
first index, so (P2) gives condition (2). The covers of the initial
segment with equal $b_j$ and strictly decreasing $a_j$ are first
occurrences, so condition (3) holds. There are at most $k$ marks. The
last assertion follows from Lemma~\ref{lem:maximal-marking}.
\end{proof}

\begin{lemma}[Rotation]\label{lem:rotation}
Let $n\ge k+1$, $v\in S_n$, $\vartheta=v(k+1)$, and let $\gamma$ be a
path from $v$ in the quantum Bruhat graph of $S_n$ whose labels are
pairwise distinct, satisfy $a_j\le k<b_j$, and satisfy (P1). Then every
edge of $\kappa_\vartheta\gamma$ is a Bruhat edge.
\end{lemma}

\begin{proof}
By Lemma~\ref{lem:arc}, we must show that each step $(a,b)$, applied to
the current permutation $x$, has $x(a)<_\vartheta x(b)$. Recall that
$\vartheta$ is the largest element for $<_\vartheta$.

By (P1), the steps with $b>k+1$ come first, and they do not touch position
$k+1$. For such a step, position $k+1$ lies strictly between $a$ and $b$
and holds $\vartheta$. By Lemma~\ref{lem:arc}, the value $\vartheta$ is
not in $(x(a),x(b))^\circ$. Neither endpoint is $\vartheta$, so after
rotation the value $n$ is not in
$(\kappa_\vartheta x(a),\kappa_\vartheta x(b))^\circ$. This forces
$\kappa_\vartheta x(a)<\kappa_\vartheta x(b)$.

The remaining steps are $(c_1,k+1),\ldots,(c_s,k+1)$ with distinct $c_l$.
Let $y_0$ be the permutation before the first of them and $y_l$ the
permutation after $l$ of them. Put $e_l=y_l(k+1)$, so $e_0=\vartheta$,
and put $x_l=y_{l-1}(c_l)$. Since the $c_l$ are distinct, position
$c_l$ is untouched before step $l$, so $x_l=y_0(c_l)\ne\vartheta$.
Moreover, after step $h$ position $c_h$ holds $e_{h-1}$ and is not
touched again.

Suppose steps $1,\ldots,l-1$ satisfy the claim, so
$e_0>_\vartheta e_1>_\vartheta\cdots>_\vartheta e_{l-1}$, but
$x_l>_\vartheta e_{l-1}$. Since $x_l<_\vartheta\vartheta=e_0$ and $x_l$
differs from every $e_h$, there is a unique $1\le h<l$ with
$e_h<_\vartheta x_l<_\vartheta e_{h-1}$.

If $c_h<c_l$, then at step $h$ the intermediate position $c_l$ holds
$x_l$, which lies strictly between $e_h$ and $e_{h-1}$ in $<_\vartheta$.
By Lemma~\ref{lem:arc} this contradicts the Bruhat property of rotated
step $h$.

If $c_l<c_h$, then at step $l$ the intermediate position $c_h$ holds
$e_{h-1}>_\vartheta x_l$. After rotation, step $l$ goes from a larger to
a smaller value, and $\kappa_\vartheta e_{h-1}$ lies in the arc from
$\kappa_\vartheta x_l$ upward. By Lemma~\ref{lem:arc}, step $l$ is not
an edge, again a contradiction.
\end{proof}

For $t\in\mathbb Z$ and $y,x\in S_n$, define the vector
$\eta^{(t)}(y,x)$ by
\[
\eta^{(t)}_j(y,x)=
\begin{cases}
\#\{a\le j:y(a)>t\ge x(a)\},&j<k,\\
\#\{b>j:y(b)\le t<x(b)\},&j\ge k,
\end{cases}
\]
where $a,b$ range over $\{1,\ldots,n\}$.

\begin{proposition}[Quantum chains are rotated Bruhat chains]
\label{prop:rotation}
Let $n\ge\max(\nu(u),k)+1$, $\vartheta=u(k+1)$, and
$\kappa=\kappa_\vartheta$.
\begin{enumerate}
\item The map $\gamma\mapsto\kappa\gamma$ is a label-preserving bijection
from $k$-chains from $u$ to Bruhat $k$-chains from $\kappa u$. Hence
$\Supp^q_k(u)=\kappa^{-1}\Supp_k(\kappa u)$ is finite, each of its
elements is the endpoint of a unique $k$-chain $\gamma(u,w)$, only the
empty chain ends at $u$, and for $w\ne u$ the number of markings of
$\gamma(u,w)$ with $p$ marks is $N_p(\kappa u,\kappa w)$.
\item $\eta(u,w)=\eta^{(\vartheta)}(u,w)$ for $w\in\Supp^q_k(u)$.
\item $|\gamma(u,w)|=\ell(\kappa w)-\ell(\kappa u)
=\ell(w)-\ell(u)+2|\eta(u,w)|\ge m_k(u,w)$, and
$F_k$, $L_k$, $O_k$, and $m_k$ are unchanged when $(u,w)$ is replaced by
$(\kappa u,\kappa w)$.
\end{enumerate}
\end{proposition}

\begin{proof}
For (1), a $k$-chain from $u$ lies in $S_n$ by Lemma~\ref{lem:rank}, and
Lemma~\ref{lem:rotation} applies to it by (P0) and (P1). By
Lemma~\ref{lem:arc}, its rotation is a path with the same labels, so it
is a Bruhat $k$-chain. Conversely, let $\delta$ be a Bruhat $k$-chain
from $\kappa u$, with first label $(a,b)$. If $b>n$, position $k+1$ lies
strictly between $a$ and $b$ and holds $n$, while
$\kappa u(a)<n<b=\kappa u(b)$. That is impossible for a Bruhat edge. By
(P1), $\delta$ lies in $S_n$, and $\kappa^{-1}\delta$ is a $k$-chain from
$u$ by Lemma~\ref{lem:arc}. The remaining assertions follow from
Lemmas~\ref{lem:bruhat-chains} and~\ref{lem:maximal-marking}, since
markings depend only on labels and a nonempty Bruhat chain increases
length.

For (2), call values greater than $\vartheta$ high and the others low. In
$<_\vartheta$ every high value precedes every low value, and within each
class $<_\vartheta$ agrees with $<$. Every step $(a,b)$ of
$\gamma=\gamma(u,w)$ has $x(a)<_\vartheta x(b)$. By Lemma~\ref{lem:arc}
it is quantum exactly when also $x(a)>x(b)$, that is, when $x(a)$ is high
and $x(b)$ is low. The value in a window position $a$ changes only at
steps with first index $a$, and it increases for $<_\vartheta$. So it
passes from high to low at most once, and that happens exactly at the
quantum steps with first index $a$. Their number is $1$ if $u(a)$ is high
and $w(a)$ is low, and $0$ otherwise. Similarly, the value in a position
$b>k$ decreases for $<_\vartheta$. The number of quantum steps with second
index $b$ is $1$ if $u(b)$ is low and $w(b)$ is high, and $0$ otherwise.
Every step has $a\le k<b$. Counting the quantum steps with $a\le j<b$ by
first index when $j<k$, and by second index when $j\ge k$, gives (2).

For (3), a Bruhat edge raises length by $1$, and a quantum edge $(a,b)$
changes it by $1-2(b-a)$. Also $|\eta|=\sum(b-a)$ over the quantum
edges. The inequality follows from Lemma~\ref{lem:maximal-marking}
applied to $\kappa\gamma$. Finally, $F_k$, $L_k$, and $O_k$ depend only
on the comparisons of $a$ with $w^{-1}(u(a))$, and
$(\kappa w)^{-1}(\kappa u(a))=w^{-1}(u(a))$.
\end{proof}

\subsection{The specialization $y=0$}

\begin{lemma}[A marking identity]\label{lem:marking-identity}
If $w'\in\Supp_k(u')\setminus\{u'\}$, then
\[
\sum_{p\ge1}(1-c)^{k-p}c^{p-1}N_p(u',w')
=(1-c)^{|F_k(u',w')|}c^{|L_k(u',w')|}.
\]
\end{lemma}

\begin{proof}
By the proof of Proposition~\ref{prop:top-pieri}, $M_k(u',w')=1$, so
\eqref{eq:single-with-M} gives
\[
b_k(u',w';t)=\beta^{d-m}t^{k-m}(1-\beta t)^{|L_k(u',w')|},
\]
with
$d=d(u',w')$ and $m=m_k(u',w')=k-|F_k(u',w')|$. The proof of
Lemma~\ref{lem:single-leading} gives
$b_k(u',w';t)=\sum_pN_p(u',w')\beta^{d-p}t^{k-p}(1-\beta t)^{p-1}$.
Multiply both expressions by $\beta^{k-d}$. Both become polynomials in
$\beta t$, and substituting $\beta t=1-c$ gives the claim.
\end{proof}

\begin{proposition}[The case $T=1$]\label{prop:T-one}
For $u\in S_\infty$ and $k\ge1$,
\[
\mathcal P_k\,\mathbf G^q_u(X;1)
=\sum_{w\in\Supp^q_k(u)}\tilde q^{\,\eta(u,w)}
(1-c)^{|F_k(u,w)|}c^{|L_k(u,w)|}\,\mathbf G^q_w(X;1).
\]
\end{proposition}

\begin{proof}
For $1\le p\le k$, recall the permutation $c[p,k]$ with Lehmer code
$(0^{k-p},1^p)$, so that $\beta^pH_{p,k}(x)=\mathbf G_{c[p,k]}(X;1)$. In
the normalized coordinates, \eqref{eq:block-columns} multiplied by
$\beta^k$ reads
\[
P_k=(1-c)^k+\sum_{p=1}^k(1-c)^{k-p}c^{p-1}\,\mathbf G_{c[p,k]}(X;1).
\]
Applying $\mathcal Q$, which is linear over $c$ and fixes $1$, gives the
same identity with $\mathcal P_k$ and $\mathbf G^q_{c[p,k]}(X;1)$.

The permutation $c[p,k]$ is the cycle $(k-p+1,k-p+2,\ldots,k+1)$, so
$\mathfrak G^Q_{c[p,k]}=G^k_p$ in the notation of
\cite{naito2024pieri}. By \cite[Theorem~2.13]{naito2024pieri}, the
identity
\[
\mathfrak G^Q_u\,\mathfrak G^Q_{c[p,k]}
=\sum_\gamma(-1)^{|\gamma|-p}N_p(\gamma)\,Q^{\eta(\gamma)}\,
\mathfrak G^Q_{\mathrm{end}(\gamma)}
\]
holds in $\mathbb Z[Q_1,Q_2,\ldots][x_1,x_2,\ldots]$. Here $\gamma$
runs over the $k$-chains from $u$, and $N_p(\gamma)$ is the number of
markings of $\gamma$ with $p$ marks. Apply $\sigma$ and
Lemma~\ref{lem:quantization}(3). Every edge changes length by an odd
amount, so $(-1)^{\ell(u)+|\gamma|+\ell(\mathrm{end}(\gamma))}=1$ and
\[
\mathbf G^q_u(X;1)\,\mathbf G^q_{c[p,k]}(X;1)
=\sum_\gamma N_p(\gamma)\,\tilde q^{\eta(\gamma)}\,
\mathbf G^q_{\mathrm{end}(\gamma)}(X;1).
\]

Combine the two displays and group by endpoint. By
Proposition~\ref{prop:rotation}(1), each $w\in\Supp^q_k(u)$ is the
endpoint of only $\gamma(u,w)$. If $w\ne u$, the coefficient of
$\mathbf G^q_w(X;1)$ is therefore
$\tilde q^{\eta(u,w)}\sum_{p\ge1}(1-c)^{k-p}c^{p-1}N_p(\kappa u,\kappa w)$.
By Lemma~\ref{lem:marking-identity} and Proposition~\ref{prop:rotation}(3),
this equals $\tilde q^{\eta(u,w)}(1-c)^{|F_k(u,w)|}c^{|L_k(u,w)|}$. The
only chain ending at $u$ is the empty chain, which has no markings with
$p\ge1$. So the coefficient of $\mathbf G^q_u(X;1)$ is
$(1-c)^k$, and $F_k(u,u)=\{1,\ldots,k\}$, $L_k(u,u)=\varnothing$.
\end{proof}

Since $Q_k(u,w;1,c)=(1-c)^{|F_k(u,w)|}c^{|L_k(u,w)|}$ by
\eqref{eq:Q-product}, Proposition~\ref{prop:T-one} is
Theorem~\ref{thm:quantum-top} at $T=1$.

\subsection{The equivariant recurrence}

Fix $u\in S_\infty$ and $k\ge1$, and choose $N$ with $u\in S_{N-1}$ and
$k<N$. Then $\mathbf G^q_u\in\Lambda\otimes\mathcal V_{N-1}$, and
$\mathcal P_k$ has degree at most one in each $X_a$, $a\le k$, and does
not involve the other $X_a$. Hence
$\mathcal P_k\mathbf G^q_u\in\Lambda\otimes\mathcal V_N$, and by
Lemma~\ref{lem:quantization}(2) there are unique
$A^q_k(u,w)\in\Lambda$ with
\[
\mathcal P_k\,\mathbf G^q_u=\sum_{w\in S_N}A^q_k(u,w)\,\mathbf G^q_w .
\]
These coefficients do not depend on $N$. We put $A^q_k(u,w)=0$ for
$w\notin S_N$. By Lemma~\ref{lem:rank}, $\Supp^q_k(u)\subseteq S_N$.
Setting $T=1$ gives the expansion in the basis
$\{\mathbf G^q_w(X;1)\}$, so Proposition~\ref{prop:T-one} gives
\begin{equation}\label{eq:A-at-one}
A^q_k(u,w)|_{T=1}=M^q_k(u,w)\,Q_k(u,w;1,c),
\qquad
M^q_k(u,w)=
\begin{cases}
\tilde q^{\,\eta(u,w)},&w\in\Supp^q_k(u),\\
0,&\text{otherwise}.
\end{cases}
\end{equation}

Let $s^T_i$, $\pi^T_i$, and $\bar\pi^T_i$ be the operators of
Subsection~\ref{sec:factorial} for the alphabet $T$, fixing $X$, $c$, and
$\tilde q$. They act on $\Lambda$ coefficientwise in $\tilde q$, and on
$\Lambda\otimes\mathcal V_N$ through the coefficients. They are linear
over functions invariant under $s^T_i$. In particular, they commute
with multiplication by $\mathcal P_k$, with $\mathcal Q$, and with the
$\pi_j$. Since $\bar\pi^T_i$ commutes with $\mathcal Q$,
Lemma~\ref{lem:left-action} also holds with $\mathbf G^q_w$ in place of
$\mathbf G_w$.

\begin{lemma}[Recurrence in $T$]\label{lem:T-recurrence}
Suppose $\ell(s_iv)=\ell(v)+1$. Then
\[
A^q_k(u,s_iv)=
\begin{cases}
\pi^T_iA^q_k(u,v),&\ell(s_iu)>\ell(u),\\
\bar\pi^T_iA^q_k(u,v)+s^T_iA^q_k(s_iu,v),&\ell(s_iu)<\ell(u).
\end{cases}
\]
\end{lemma}

\begin{proof}
Choose $N$ so large that all four of $u,s_iu,v,s_iv$ lie in $S_{N-1}$, and
apply $\bar\pi^T_i$ to the expansion of $\mathcal P_k\mathbf G^q_u$. By
Lemma~\ref{lem:left-action}, the left side becomes
$\mathcal P_k\mathbf G^q_u$ or $-\mathcal P_k\mathbf G^q_{s_iu}$. On the
right side, the product rule and Lemma~\ref{lem:left-action} show that
$\mathbf G^q_v$ arises only from $w=v$, with coefficient
$\pi^T_iA^q_k(u,v)+s^T_iA^q_k(u,v)=\bar\pi^T_iA^q_k(u,v)$, and from $w=s_iv$,
with coefficient $-s^T_iA^q_k(u,s_iv)$. Comparing coefficients of
$\mathbf G^q_v$ gives
\[
s^T_iA^q_k(u,s_iv)=
\begin{cases}
\bar\pi^T_iA^q_k(u,v)-A^q_k(u,v),&\ell(s_iu)>\ell(u),\\
\bar\pi^T_iA^q_k(u,v)+A^q_k(s_iu,v),&\ell(s_iu)<\ell(u).
\end{cases}
\]
Apply $s^T_i$ and use $s^T_i\bar\pi^T_i=\bar\pi^T_i$ and $\bar\pi^T_i-s^T_i=\pi^T_i$.
\end{proof}

\subsection{The quantum multiplier}

When $\ell(s_iv)=\ell(v)+1$, let $\mu_k(u,v;i)$ be the number $\mu$ of
Lemma~\ref{lem:two-values}. It is unique because $Q_k(u,s_iv)\ne0$, and
it depends only on $k$ and the positions $u^{-1}(i)$, $u^{-1}(i+1)$,
$v^{-1}(i)$, $v^{-1}(i+1)$. Write $\mathbb 1_k(u,w)=1$ if
$w\in\Supp_k(u)$ and $\mathbb 1_k(u,w)=0$ otherwise.

\begin{lemma}[Classical multiplier recurrence]
\label{lem:classical-multiplier}
If $\ell(s_iv)=\ell(v)+1$, then
\[
\mathbb 1_k(u,s_iv)=\mu_k(u,v;i)\,\mathbb 1_k(u,v)
+[\ell(s_iu)<\ell(u)]\,\mathbb 1_k(s_iu,v).
\]
\end{lemma}

\begin{proof}
By Proposition~\ref{prop:top-pieri}, $M_k=\mathbb 1_k$. The two
factorizations of $A_k(u,s_iv)$ in Proposition~\ref{prop:factorization}
have the respective first factors given by the right side of the claim
and $\mathbb 1_k(u,s_iv)$. Since both are multiplied by the nonzero
$Q_k(u,s_iv)$, those first factors are equal, proving the claim.
\end{proof}

For $1\le t\le n$ and $y,x\in S_n$, put
\[
M^{(t)}(y,x)=\tilde q^{\,\eta^{(t)}(y,x)}\,
\mathbb 1_k(\kappa_ty,\kappa_tx).
\]
If $n\ge\max(\nu(u),k)+1$, Proposition~\ref{prop:rotation} shows that
\begin{equation}\label{eq:Mq-rotated}
M^q_k(u,x)=M^{(u(k+1))}(u,x)\qquad(x\in S_n).
\end{equation}

\begin{lemma}[Rotated multipliers]\label{lem:rotated-multiplier}
Let $1\le t\le n$, $y,x\in S_n$, and $1\le i<n$ with $i\ne t$ and
$\ell(s_ix)=\ell(x)+1$. Then
\[
M^{(t)}(y,s_ix)=\mu_k(y,x;i)\,M^{(t)}(y,x)
+[\ell(s_iy)<\ell(y)]\,M^{(t)}(s_iy,x).
\]
\end{lemma}

\begin{proof}
Since $i\ne t$, the values $i$ and $i+1$ are both at most $t$ or both
greater than $t$. Hence $i'=\kappa_t(i)<n$, $\kappa_t(i+1)=i'+1$, and
$\kappa_ts_i=s_{i'}\kappa_t$. Left multiplication by $\kappa_t$ does not
change the position of any value, so $\ell(s_{i'}\kappa_tx)>\ell(\kappa_tx)$,
$[\ell(s_{i'}\kappa_ty)<\ell(\kappa_ty)]=[\ell(s_iy)<\ell(y)]$, and
$\mu_k(\kappa_ty,\kappa_tx;i')=\mu_k(y,x;i)$. Moreover, $s_i$ preserves
$\{1,\ldots,t\}$, so the three vectors $\eta^{(t)}(y,s_ix)$,
$\eta^{(t)}(y,x)$, and $\eta^{(t)}(s_iy,x)$ coincide. Apply
Lemma~\ref{lem:classical-multiplier} to $\kappa_ty$, $\kappa_tx$, and
$i'$, and multiply by $\tilde q^{\,\eta^{(t)}(y,x)}$.
\end{proof}

Along a Bruhat $k$-chain, every step $(a,b)$ exchanges values
$y(a)<y(b)$. Thus the value in a position $b>k$ only decreases, and the
value in a window position only increases. Consequently:
\begin{enumerate}
\item[(O1)] the value $1$ never leaves a position $b>k$, and the value $n$
never leaves a window position;
\item[(O2)] the value $1$ leaves a window position at most once, for a
position $b>k$, and the value $n$ leaves a position $b>k$ at most once,
for a window position.
\end{enumerate}

\begin{lemma}[A second rotation]\label{lem:second-rotation}
Let $n\ge\max(\nu(u),k+1)+1$ and $\vartheta=u(k+1)$, so that
$\vartheta\le n-1$. Put $g=u^{-1}(\vartheta+1)$, $E=\Supp^q_k(u)$, and
$E^\circ=\{x\in E:x(g)=\vartheta+1\}$.
\begin{enumerate}
\item[(a)] If $g>k$, then $E^\circ=E$.
\item[(b)] For $x\in S_n$, $x\in E^\circ$ if and only if
$\kappa_{\vartheta+1}x\in\Supp_k(\kappa_{\vartheta+1}u)$.
\item[(c)] $M^q_k(u,x)=M^{(\vartheta+1)}(u,x)$ for
$x\in S_n\setminus(E\setminus E^\circ)$.
\item[(d)] If $x\in E\setminus E^\circ$, then
$x^{-1}(\vartheta)<x^{-1}(\vartheta+1)$ and $x^{-1}(\vartheta+1)>k$.
\end{enumerate}
\end{lemma}

\begin{proof}
Put $\kappa=\kappa_\vartheta$ and $\kappa'=\kappa_{\vartheta+1}=\kappa_1\kappa$,
so that $\kappa u(g)=1$, $\kappa u(k+1)=n$, and $\kappa'u(g)=n$. For
$x\in E$, $\kappa\gamma(u,x)$ is a Bruhat $k$-chain from $\kappa u$ to
$\kappa x$ by Proposition~\ref{prop:rotation}.

(a) If $g>k$ and $x\in E$, (O1) applied to $\kappa\gamma(u,x)$ gives
$\kappa x(g)=1$, that is, $x(g)=\vartheta+1$.

(b) Let $x\in E^\circ$. In $\kappa\gamma(u,x)$, the value $1$ starts and
ends in position $g$. By (O1) and (O2) it never moves, because once it
leaves a window position it cannot return. The map $\kappa_1$ preserves
the order of the values $2,\ldots,n$, so by Lemma~\ref{lem:arc},
$\kappa'\gamma(u,x)=\kappa_1\kappa\gamma(u,x)$ is a Bruhat $k$-chain
from $\kappa'u$ to $\kappa'x$.

Conversely, let $\delta$ be a Bruhat $k$-chain from $\kappa'u$ to
$\kappa'x\in S_n$. A position $b>n$ is fixed by $\kappa'x$, while its
value would strictly decrease if $\delta$ used it, so $\delta$ lies in
$S_n$. By Lemmas~\ref{lem:arc} and~\ref{lem:bruhat-chains},
$\kappa'^{-1}\delta$ is a $k$-chain from $u$ to $x$, so $x\in E$. If
$g>k$, then $x\in E^\circ$ by (a). If $g\le k$, (O1) shows that the value
$n$ stays in position $g$ along $\delta$, so again $x(g)=\vartheta+1$.

(c) The thresholds $\vartheta$ and $\vartheta+1$ classify every value
other than $\vartheta+1$ in the same way. If $x\in E^\circ$, then
$\vartheta+1$ occupies position $g$ in both $u$ and $x$, so
$\eta^{(\vartheta+1)}(u,x)=\eta^{(\vartheta)}(u,x)=\eta(u,x)$ by
Proposition~\ref{prop:rotation}(2). Together with (b), this gives
$M^q_k(u,x)=M^{(\vartheta+1)}(u,x)$. If $x\notin E$, both sides vanish
by (b).

(d) By (a), $g\le k$. In $\kappa\gamma(u,x)$ the value $1$ leaves window
position $g$, so by (O2) and (O1) it ends in some position $b>k$. Thus
$x^{-1}(\vartheta+1)=b>k$. The value $n$ starts in position $k+1$, so by
(O1) and (O2) it ends either in position $k+1$ or in the window. In the
first case $b\ne k+1$. In both cases
$x^{-1}(\vartheta)=(\kappa x)^{-1}(n)<b$.
\end{proof}

\begin{proposition}[Quantum multiplier recurrence]
\label{prop:quantum-multiplier}
If $\ell(s_iv)=\ell(v)+1$, then
\[
M^q_k(u,s_iv)=\mu_k(u,v;i)\,M^q_k(u,v)
+[\ell(s_iu)<\ell(u)]\,M^q_k(s_iu,v).
\]
\end{proposition}

\begin{proof}
Choose $n\ge\max(\nu(u),\nu(v),k+1,i+1)+1$. Then
$\nu(s_iu)\le n-1$, so Proposition~\ref{prop:rotation} and
Lemma~\ref{lem:second-rotation} apply to $u$ and to $s_iu$, and
$v,s_iv\in S_n$. Put $\vartheta=u(k+1)\le n-1$, $\mu=\mu_k(u,v;i)$, and
$\epsilon=[\ell(s_iu)<\ell(u)]$. Note that $s_iu(k+1)=s_i(\vartheta)$.
In each case below we find $t\ne i$ for which
Lemma~\ref{lem:rotated-multiplier} applies and the relevant values of
$M^q_k$ agree with those of $M^{(t)}$.

If $\vartheta\notin\{i,i+1\}$, take $t=\vartheta$ and use
\eqref{eq:Mq-rotated} for $u$ and for $s_iu$.

If $\vartheta=i+1$, take $t=i+1$. Equation \eqref{eq:Mq-rotated} gives
$M^q_k(u,\cdot)=M^{(i+1)}(u,\cdot)$ on $S_n$. If $\epsilon=1$, then
$s_iu(k+1)=i$, and the value $i+1$ lies in position $u^{-1}(i)>k+1$ of
$s_iu$. By Lemma~\ref{lem:second-rotation}(a) and (c), applied to
$s_iu$, $M^q_k(s_iu,\cdot)=M^{(i+1)}(s_iu,\cdot)$ on $S_n$.

If $\vartheta=i$, take $t=i+1$. Since $s_iu(k+1)=i+1$,
\eqref{eq:Mq-rotated} gives $M^q_k(s_iu,\cdot)=M^{(i+1)}(s_iu,\cdot)$.
Let $E$, $E^\circ$, and $g=u^{-1}(i+1)$ be as in
Lemma~\ref{lem:second-rotation}. Every $x\in E\setminus E^\circ$ satisfies
$x^{-1}(i)<x^{-1}(i+1)$, so $s_iv\notin E\setminus E^\circ$ and
$M^q_k(u,s_iv)=M^{(i+1)}(u,s_iv)$. If also $v\notin E\setminus E^\circ$,
we are done. Otherwise $g\le k$ and $v^{-1}(i+1)>k$ by
Lemma~\ref{lem:second-rotation}(a) and (d). In the notation of the proof
of Lemma~\ref{lem:two-values}, $q=g\le k<k+1=p$ and $s>k\ge q$, so the
local factor is $f=B$ and $\mu=0$. Lemma~\ref{lem:rotated-multiplier}
now reads $M^{(i+1)}(u,s_iv)=\epsilon M^{(i+1)}(s_iu,v)$. Both values agree
with the corresponding values of $M^q_k$, and the term
$\mu M^q_k(u,v)$ vanishes.
\end{proof}

\subsection{Rigidity and the proofs}

\begin{lemma}[Rigidity]\label{lem:rigidity}
Let $\epsilon_1,\epsilon_2,\ldots\in\{0,1\}$ and
$\Omega_i=\pi^T_i+\epsilon_is^T_i$. Let $h\in\Lambda$. Suppose that, for
every $w\in S_\infty$, some reduced word $w=s_{i_1}\cdots s_{i_e}$
satisfies $(\Omega_{i_1}\cdots\Omega_{i_e}h)|_{T=1}=0$. Then $h=0$.
\end{lemma}

\begin{proof}
The operators $\Omega_i$ and the specialization $T=1$ act coefficientwise
in $\tilde q$, so we may assume $h\in\mathcal R$. Let
$\mathcal S=\mathbb Q[c][t_1,t_2,\ldots]$, graded by degree in $t$, and
let $\widehat{\mathcal S}=\prod_{m\ge0}\mathcal S_m$ be its completion.
The homomorphism $\mathcal R\to\widehat{\mathcal S}$ given by
$T_a^{\pm1}\mapsto(1+t_a)^{\pm1}$ is injective, and $T=1$ corresponds to
taking the component of degree $0$. Since $T_i-T_{i+1}=t_i-t_{i+1}$, we have
$\pi^T_i=(1+t_i)\partial_i$, where
$\partial_if=(f-s_if)/(t_i-t_{i+1})$ lowers degree by one.

Suppose $h\ne0$, and let $h_{(d)}$ be its nonzero component of lowest
degree. If every component of $f$ has degree at least $m$, then
$\Omega_if-\partial_if_{(m)}$ has only components of degree at least $m$,
because $\partial_i(f-f_{(m)})$, $t_i\partial_if$, and $s_if$ do. By induction,
$\Omega_{i_1}\cdots\Omega_{i_e}h-\partial_{i_1}\cdots\partial_{i_e}h_{(d)}$
has only components of degree greater than $d-e$. Expand
$h_{(d)}=\sum_{w'}a_{w'}\mathfrak S_{w'}(t)$ in Schubert polynomials,
with $a_{w'}\in\mathbb Q[c]$ and $\ell(w')=d$, and choose $w'$ with
$a_{w'}\ne0$. For a reduced word of $w'$,
$\partial_{i_1}\cdots\partial_{i_d}\mathfrak S_v=\delta_{v,w'}$ whenever
$\ell(v)=d$ \cite{notes}. Hence the degree-zero component of
$\Omega_{i_1}\cdots\Omega_{i_d}h$ is $a_{w'}\ne0$, a contradiction.
\end{proof}

\begin{proof}[Proof of Theorem~\ref{thm:quantum-top}]
Finiteness and uniqueness of chains are
Proposition~\ref{prop:rotation}(1). By the definition of
$A^q_k(u,w)$, it remains to show that
\[
A^q_k(u,w)=M^q_k(u,w)\,Q_k(u,w;T,c)
\]
for all $u,w$. We induct on $\ell(u)$. Fix $u$, assume the claim for all
shorter permutations, and put
$\Delta(w)=A^q_k(u,w)-M^q_k(u,w)Q_k(u,w;T,c)$ and
$\epsilon_i=[\ell(s_iu)<\ell(u)]$.

Let $\ell(s_iv)=\ell(v)+1$ and $\mu=\mu_k(u,v;i)$. Apply
Lemma~\ref{lem:two-values} with the variables $T$ in place of $X$. If
$\epsilon_i=0$, it gives $\pi^T_iQ_k(u,v;T,c)=\mu Q_k(u,s_iv;T,c)$. Since
$M^q_k$ does not involve $T$, Lemma~\ref{lem:T-recurrence} and
Proposition~\ref{prop:quantum-multiplier} give
$\Delta(s_iv)=\pi^T_i\Delta(v)$. If $\epsilon_i=1$, it gives
$\bar\pi^T_iQ_k(u,v;T,c)=\mu Q_k(u,s_iv;T,c)$ and
$s^T_iQ_k(s_iu,v;T,c)=Q_k(u,s_iv;T,c)$. By induction,
$A^q_k(s_iu,v)=M^q_k(s_iu,v)Q_k(s_iu,v;T,c)$, so
Lemma~\ref{lem:T-recurrence} and Proposition~\ref{prop:quantum-multiplier}
give $\Delta(s_iv)=\bar\pi^T_i\Delta(v)$.

Thus $\Delta(s_iv)=\Omega_i\Delta(v)$ whenever
$\ell(s_iv)=\ell(v)+1$, with $\Omega_i$ as in Lemma~\ref{lem:rigidity}.
For a reduced word $w=s_{i_1}\cdots s_{i_e}$ this gives
$\Delta(w)=\Omega_{i_1}\cdots\Omega_{i_e}\Delta(e)$. By
\eqref{eq:A-at-one}, $\Delta(w)|_{T=1}=0$ for every $w$. Lemma~\ref{lem:rigidity}
gives $\Delta(e)=0$, and hence $\Delta(w)=0$ for every $w$.
\end{proof}

\begin{proof}[Proof of Corollary~\ref{cor:quantum-original}]
Regard $\beta$ as an additional scalar, and extend $\mathcal Q$ linearly
over $\beta^{\pm1}$. Then $x_i=(X_i-1)/\beta$ and
$y_a=(T_a^{-1}-1)/\beta$, and the conditions defining $\mathcal V_n$ are
the same in the variables $x$ and $X$. For $0\le i\le j$,
\[
\beta^ie_i(x_1,\ldots,x_j)=e_i(X_1-1,\ldots,X_j-1)
=\sum_{r=0}^i(-1)^{i-r}\binom{j-r}{i-r}e_r(X_1,\ldots,X_j).
\]
Hence $\mathcal Q$ maps $\prod_j\beta^{i_j}e_{i_j}(x_1,\ldots,x_j)$ to
$\prod_j\epsilon^j_{i_j}$, where
\[
\epsilon^j_i=\sum_{r=0}^i(-1)^{i-r}\binom{j-r}{i-r}\widehat e^{\,j}_r
=(-1)^i\sigma\bigl(\widehat E^j_i\bigr)
\]
and $\widehat E^j_i=\sum_r(-1)^r\binom{j-r}{i-r}F^j_r$ is the polynomial of
\cite{lenart2006quantum}. By
\cite[Proposition~3.22(1)]{lenart2006quantum}, every monomial
$x^aQ^b$ of $\widehat E^j_i$, in the variables of
\cite{lenart2006quantum}, has $|a|+2|b|\ge i$. In our coordinates
$\sigma$ sends it to $(-\beta x)^a(\beta^2q)^b$. Therefore
$\beta^{-i}\epsilon^j_i\in\mathbb Z[\beta,q][x]$, and
$\beta^{-i}\epsilon^j_i|_{q=0}=e_i(x_1,\ldots,x_j)$.

For $w\in S_n$, Lemma~\ref{lem:quantization}(1) and
\cite[Proposition~2.7]{lenart2006quantum} give
$\groth_w(x;y)=\sum_Ic_I\prod_je_{i_j}(x_1,\ldots,x_j)$ with
$c_I\in\mathbb Z[\beta,y]$. Therefore
\[
\groth^q_w=\sum_Ic_I\prod_j\beta^{-i_j}\epsilon^j_{i_j},\qquad
\Pi^q_k=\sum_{i=0}^kt^{k-i}\beta^{-i}\epsilon^k_i,
\]
which proves the first assertion. Now substitute into
\eqref{eq:quantum-top}. Both sides are polynomials in $\tilde q$, and the
substitution gives an identity in $R[\beta^{-1},t,q][x]$. Using
$\mathbf G^q_w=\beta^{\ell(w)}\groth^q_w$,
$\mathcal P_k=\beta^k\Pi^q_k$, $\tilde q^{\,\eta}=\beta^{2|\eta|}q^\eta$,
$T_{u(i)}-c=\beta\bigl(t-y_{u(i)}/(1+\beta y_{u(i)})\bigr)$, and
$|F_k(u,w)|=k-m_k(u,w)$, divide by $\beta^{k+\ell(u)}$. The resulting
power of $\beta$ is
$\ell(w)-\ell(u)+2|\eta(u,w)|-m_k(u,w)=|\gamma(u,w)|-m_k(u,w)\ge0$ by
Proposition~\ref{prop:rotation}(3). Both sides therefore lie in
$R[t,q][x]$, which embeds in $R[\beta^{-1},t,q][x]$.
\end{proof}

\begin{proof}[Proof of Theorem~\ref{thm:quantum-factorial}]
By \eqref{eq:E-from-top}, $\mathbf G_{c[p,k]}(X;Z)$ is obtained from
$\prod_{a\le k}(X_aZ_1^{-1}-1)$ by operators acting only on $Z$. It is
therefore a combination of the $e_i(X_1,\ldots,X_k)$, so $\mathcal E_{p,k}(x;z)$
is symmetric in $x_1,\ldots,x_k$ and of degree at most one in each of
them. Hence $\mathcal E_{p,k}(x;z)=\sum_{i=0}^ka_i\,e_i(x_1,\ldots,x_k)$, where
$a_i\in\mathbb Z[\beta,z]$ is the coefficient of $x_1\cdots x_i$. As in
the proof of Corollary~\ref{cor:quantum-original},
$\mathcal E^q_{p,k}=\sum_ia_i\beta^{-i}\epsilon^k_i$. This proves the first
assertion.

For the formula, adjoin the $Z_j^{\pm1}$ to the coefficients, and put
$\mathbf G^q_w(X;Z)=\mathcal Q(\mathbf G_w(X;Z))$. Both sides of
\eqref{eq:quantum-top} are polynomials in $c$, so we may set $c=Z_1$.
Since $\mathcal Q$ is linear over $c$,
$\mathcal P_k|_{c=Z_1}=\mathcal Q(P_k(X;Z_1))
=Z_1^k\,\mathbf G^q_{c[k,k]}(X;Z)$. With $g_{u,w}$ as in the proof of
Theorem~\ref{thm:factorial-pieri}, \eqref{eq:Q-product} gives
\[
\mathbf G^q_{c[k,k]}(X;Z)\,\mathbf G^q_u(X;T)
=\sum_{w\in\Supp^q_k(u)}\tilde q^{\,\eta(u,w)}\,g_{u,w}(\zeta_1)\,
\mathbf G^q_w(X;T).
\]
The operators $\bar\pi^Z_i$ commute with $\mathcal Q$, so applying $\mathcal Q$
to \eqref{eq:E-from-top} gives
\[
\mathbf G^q_{c[p,k]}(X;Z)
=(-\bar\pi^Z_{k-p})\cdots(-\bar\pi^Z_1)\,\mathbf G^q_{c[k,k]}(X;Z).
\]
The rest of the
proof of Theorem~\ref{thm:factorial-pieri} applies verbatim.
It also uses $\mathbf G^q_w=\beta^{\ell(w)}\groth^q_w$ and
$\tilde q^{\,\eta}=\beta^{2|\eta|}q^\eta$. The resulting power of $\beta$
is
$\ell(w)-\ell(u)+2|\eta(u,w)|-m_k(u,w)=|\gamma(u,w)|-m_k(u,w)\ge0$ by
Proposition~\ref{prop:rotation}(3). As before, $W^{(k-p)}_{u,w}\in R[z]$,
so every coefficient lies in $R[z,q]$.
The identity therefore descends from $R[\beta^{-1},z,q][x]$ to
$R[z,q][x]$.
\end{proof}

\subsection{Quantum triple positivity}\label{sec:quantum-positivity}

\begin{corollary}[Quantum triple positivity for Pieri products]
\label{cor:quantum-pieri-positive}
Every coefficient in Theorem~\ref{thm:quantum-factorial} belongs to
$\mathcal S_\beta(y,z)[q_1,q_2,\ldots]$. More precisely, the coefficient
of $\groth^q_w(x;y)$ on the support is
\[
q^{\eta(u,w)}\beta^{|\gamma(u,w)|-m_k(u,w)}W^{(k-p)}_{u,w}(y,z),
\]
a monomial in $q$ times an element of $\mathcal S_\beta(y,z)$.
\end{corollary}

\begin{proof}
The weight $W^{(k-p)}_{u,w}$ is the same as in the classical case, a sum
of products of $\beta$, the $R_{ja}$, and the $U_{ja}$. The remaining exponent is nonnegative
because $|\gamma(u,w)|\ge m_k(u,w)$ by
Proposition~\ref{prop:rotation}(3).
\end{proof}

For example, the $k=1$ quantum example above becomes
\begin{align*}
\mathcal E^q_{1,1}(x;z)\,\groth^q_{21}(x;y)
={}&(z_1\fgn\overline{y_2})\,\groth^q_{21}(x;y)\\
&+\bigl(1+\beta(z_1\fgn\overline{y_2})\bigr)\bigl(\groth^q_{312}(x;y)
+\beta q_1\,\groth^q_{132}(x;y)+q_1\bigr),
\end{align*}
which is subtraction-free in $\beta$, $q_1$, and $z_1\fgn\overline{y_2}$.
This suggests the following extension of Gao and Xiong's conjecture.

\begin{conjecture}[Triple quantum $K$-theoretic positivity]
\label{conj:quantum-triple-positive}
Define the stabilized triple quantum Grothendieck coefficients by
\begin{equation}\label{eq:quantum-triple-coefficients}
\groth^q_u(x;y)\,\groth^q_v(x;z)
=\sum_{w,\eta}q^\eta C_{u,v}^{w,\eta}(y,z;\beta)\,\groth^q_w(x;y),
\end{equation}
where $\eta$ ranges over finitely supported vectors of nonnegative
integers. For all $u,v,w\in S_\infty$ and all $\eta$,
\[
C_{u,v}^{w,\eta}(y,z;\beta)\in\mathcal S_\beta(y,z).
\]
Equivalently, every full coefficient of $\groth^q_w(x;y)$ is a
polynomial with nonnegative integer coefficients in
$\beta$, the $q_i$, and the $z_j\fgn\overline{y_a}$.
\end{conjecture}

The expansion is finite by the algorithm of Section~\ref{sec:algorithm}.
The quantum variables here are $q_i$, with $\tilde q_i=\beta^2q_i$,
not the unrescaled $\tilde q_i$.
At $q=0$ the conjecture is precisely Gao--Xiong positivity.
At $\beta=0$ it is the triple quantum Schubert positivity proved by
Xiao and Yue in the appendix to \cite{samuelquantum}, with
$(y,z)$ replaced by $(-y,-z)$ to account for our convention.
Corollary~\ref{cor:quantum-pieri-positive} proves the conjecture for
$v=c[p,k]$.

The grading $\deg\beta=-1$, $\deg y_a=\deg z_j=1$, and $\deg q_i=2$
makes the conjecture compatible with the usual $K$-theoretic signs.
Every coefficient in \eqref{eq:quantum-triple-coefficients} is homogeneous
of degree
$\ell(u)+\ell(v)-\ell(w)-2|\eta|$.
A positive expression can therefore be chosen so that each monomial
$\beta^bR_{j_1a_1}\cdots R_{j_Na_N}$ satisfies
\[
N-b=\ell(u)+\ell(v)-\ell(w)-2|\eta|.
\]
In particular, at $\beta=-1$, put
$V_{ja}=(1-z_j)/(1-y_a)-1=-R_{ja}|_{\beta=-1}$.
The conjecture implies
\[
(-1)^{\ell(u)+\ell(v)-\ell(w)}
C_{u,v}^{w,\eta}(y,z;-1)\in\mathbb Z_{\ge0}[V_{ja}:j,a\ge1].
\]
There is no additional quantum-degree sign, since $2|\eta|$ is even.
As in cohomology, triple positivity allows all pairs $(j,a)$ and does
not by itself give positivity in a fixed set of simple roots at $z=y$.

The positive Pieri recurrences can be iterated for products of the
one-column factors $\mathcal E_{p,k}$, or of $\mathcal E^q_{p,k}$ in the quantum case.
The algorithm in Section~\ref{sec:algorithm} instead uses the
layer factors $L_{p,k}$ and $L^q_{p,k}$.

\subsection{Parabolic reduction with three alphabets}\label{sec:parabolic}

The passage from equivariant to triple constants is analogous to the
parabolic comparison in \cite{samuelquantum}, but the reduction itself
is different: Kato's map sums over output cosets and specializes the
Levi Novikov variables to $1$. We work in finite rank throughout this
subsection.

Fix $G=SL_n$ and $\mathbb T\subseteq B\subseteq P$, where $\mathbb T$
is a maximal torus, $B$ is a Borel subgroup, and $P$ is a standard
parabolic subgroup. Put
$W=S_n$, $I=\{1,\ldots,n-1\}$, and let $J\subseteq I$ index the simple
reflections generating $W_J$. Write
\[
W^P=\{w\in W:\ell(ws_j)>\ell(w)\text{ for all }j\in J\},
\qquad \lfloor w\rfloor_P=\min(wW_J).
\]
For an effective degree $d=(d_i)_{i\in I}$, let
$\operatorname{pr}_Jd=(d_i)_{i\notin J}$ be its image in
$H_2(G/P,\mathbb Z)$.

We first keep $\beta$ arbitrary. Let $a*b$ denote the Demazure product,
characterized by associativity and
$a*s_i=as_i$ if $\ell(as_i)>\ell(a)$, and $a*s_i=a$ otherwise. Define
\begin{equation}\label{eq:groth-alphabet-transition}
D^\beta_{v,b}(y,z)=
\sum_{\substack{a\in W\\a*b=v}}
\beta^{\ell(a)+\ell(b)-\ell(v)}\,\groth_a(\overline y;z),
\qquad
\overline y=(\overline{y_1},\ldots,\overline{y_n}).
\end{equation}
These are finite sums in
$\mathbb Z[\beta,y,z][(1+\beta y_i)^{-1}:1\le i\le n]$.

\begin{lemma}[Cauchy identity and parabolic support]\label{lem:groth-cauchy}
For $v\in W$,
\begin{equation}\label{eq:groth-quantum-cauchy}
\groth^q_v(x;z)=\sum_{b\in W}D^\beta_{v,b}(y,z)\,\groth^q_b(x;y).
\end{equation}
If $v\in W^P$, then $D^\beta_{v,b}=0$ for $b\notin W^P$.
Also $D^\beta_{v,b}(y,y)=\delta_{v,b}$.
\end{lemma}

\begin{proof}
The type $A$ star-Cauchy formula
\cite[Theorem~4.3 and Section~7.4]{xiong2021cauchy} reads, in our conventions,
\[
\groth_v(x;z)=
\sum_{\substack{a,b\in W\\a*b=v}}
\beta^{\ell(a)+\ell(b)-\ell(v)}
\groth_a(\overline y;z)\,\groth_b(x;y).
\]
In the additive coordinates of its Section~7.2, the convention change
replaces the parameter by $-\beta$ and the second and third alphabets
by $\overline y$ and $\overline z$. This gives
\eqref{eq:groth-quantum-cauchy} at $q=0$.
Following the coefficient-linear quantization argument of
\cite[Theorem~8.6]{lenart2006quantum}, apply $\mathcal Q$ in the $x$
variables, extended over $\beta^{\pm1},y,z$,
and then set $\tilde q_i=\beta^2q_i$. Each $D^\beta_{v,b}$ is a
coefficient for this linear map, so it is unchanged. Both sides lie in
the coefficient ring displayed above with $q,x$ adjoined, proving the
identity without inverting $\beta$.

If $a*b=v$ and $bs_j<b$, then
$v*s_j=a*(b*s_j)=a*b=v$. Thus every right descent of $b$ is a right
descent of $v$, proving the parabolic assertion. Finally,
$\groth_a(\overline y;y)=\delta_{a,e}$ gives the diagonal assertion.
\end{proof}

For the geometric reduction, specialize $\beta=-1$ and write $Q_i$ for
the Novikov variables; these are the variables $\tilde q_i$ above.
Let $A=R(\mathbb T)$ be the integral character ring, interpreting
$(1-y_i)^{-1}$ as the diagonal torus characters; for $SL_n$ their
product is $1$. Denote the opposite
Schubert structure sheaf classes by $\mathcal O_w^B$ and
$\mathcal O_w^P$. We use the polynomial quantum rings
\[
QK_{\mathbb T}^{\mathrm{pol}}(G/B)
=\bigoplus_{w\in W}A[Q_i:i\in I]\,\mathcal O_w^B,
\qquad
QK_{\mathbb T}^{\mathrm{pol}}(G/P)
=\bigoplus_{w\in W^P}A[Q_i:i\notin J]\,\mathcal O_w^P .
\]
They are closed under quantum multiplication by the finiteness theorem
of Anderson--Chen--Tseng \cite{anderson2022finiteness}.
Kato's reduction \cite[Theorem~2.19]{kato2026partial} is the
$A$-algebra homomorphism
\begin{equation}\label{eq:kato-map}
\rho_J:QK_{\mathbb T}^{\mathrm{pol}}(G/B)\longrightarrow
QK_{\mathbb T}^{\mathrm{pol}}(G/P),
\qquad
Q^d\mathcal O_r^B\longmapsto
Q^{\operatorname{pr}_Jd}\mathcal O_{\lfloor r\rfloor_P}^P .
\end{equation}
In particular, $\rho_J(Q_j)=1$ for $j\in J$. Although Kato works with
complexified groups, the displayed map and its multiplicativity descend
to $A$: the Schubert modules are free over $A$, their structure constants
are integral, and complexification is injective on these modules.

Put $D_{v,b}=\left.D^\beta_{v,b}\right|_{\beta=-1}$.
After adjoining the independent variables $z$ to $A$,
define the coefficient-alphabet change on a partial flag by
\[
\mathcal O_v^P(y;z)=\sum_{b\in W^P}D_{v,b}(y,z)\,\mathcal O_b^P
\qquad(v\in W^P).
\]
Use the same definition for $B$, summing over $b\in W$.
To see that this is the classical alphabet change, ordinary pullback
along $G/B\to G/P$ sends $\mathcal O_b^P$ to $\mathcal O_b^B$ for
$b\in W^P$ and is injective. The classical case of
Lemma~\ref{lem:groth-cauchy} therefore identifies the pullback of the
displayed class with $\groth_v(x;z)|_{\beta=-1}$.
We view this class in the underlying module of the quantum ring;
at $z=y$ it is $\mathcal O_v^P$.
For $B$, Lemma~\ref{lem:groth-cauchy} and
\cite{maeno2024presentation2} identify $\mathcal O_v^B(y;z)$ with the
class of $\groth_v^q(x;z)|_{\beta=-1}$ in the ring with coefficient
alphabet $y$. This definition requires no choice of polynomial
representatives for partial flags.

Define the finite-rank triple coefficients by
\begin{equation}\label{eq:parabolic-triple-coefficients}
\mathcal O_u^P\star\mathcal O_v^P(y;z)
=\sum_{w\in W^P}N_{u,v}^{w,P}(y,z;Q)\,\mathcal O_w^P,
\qquad N_{u,v}^{w,P}\in A[z][Q_i:i\notin J],
\end{equation}
and similarly define $N_{u,v}^{r,B}$ for complete flags.

\begin{theorem}[Triple parabolic reduction]\label{thm:triple-parabolic}
For $u,v,w\in W^P$,
\begin{equation}\label{eq:triple-parabolic}
N_{u,v}^{w,P}(y,z;Q)
=\left.\sum_{r\in wW_J}N_{u,v}^{r,B}(y,z;Q)\right|_{Q_j=1,\ j\in J}.
\end{equation}
Equivalently, writing $N_{u,v}^{r,d,B}$ and $N_{u,v}^{w,d_P,P}$ for the
coefficients of $Q^d$ and $Q^{d_P}$, respectively,
\[
N_{u,v}^{w,d_P,P}(y,z)
=\sum_{r\in wW_J}
\ \sum_{\substack{d\in\mathbb Z_{\ge0}^{I}\\\operatorname{pr}_Jd=d_P}}
N_{u,v}^{r,d,B}(y,z).
\]
Only finitely many summands are nonzero.
\end{theorem}

\begin{proof}
Extend $\rho_J$ over $A[z]$. By Lemma~\ref{lem:groth-cauchy}, all
nonzero terms in the alphabet change for $v\in W^P$ have $b\in W^P$.
Therefore
\[
\rho_J\bigl(\mathcal O_v^B(y;z)\bigr)
=\sum_{b\in W^P}D_{v,b}(y,z)\,\mathcal O_b^P
=\mathcal O_v^P(y;z).
\]
Also $\rho_J(\mathcal O_u^B)=\mathcal O_u^P$.
Apply the algebra homomorphism $\rho_J$ to the complete-flag version of
\eqref{eq:parabolic-triple-coefficients}, and collect the terms with
$\lfloor r\rfloor_P=w$. This proves \eqref{eq:triple-parabolic}.
Taking the coefficient of $Q^{d_P}$ proves the second formula.
Finiteness follows from the finite alphabet change and the polynomial
quantum multiplication.
\end{proof}

\begin{corollary}[$\beta$-normalization]\label{cor:beta-parabolic}
Work over $A[\beta^{\pm1},z]$, keeping the torus characters fixed.
Write the geometric alphabets as $-\beta y,-\beta z$, so that the
characters are now $(1+\beta y_i)^{-1}$, and set $Q_i=\beta^2q_i$.
Rescale the Schubert
vector indexed by $w$, including its alphabet-changed version, by
$(-\beta)^{-\ell(w)}$. Let
$N_{u,v}^{w,P,\beta}$ and $N_{u,v}^{r,B,\beta}$ denote the triple
coefficients in these bases. Then
\begin{equation}\label{eq:beta-parabolic}
N_{u,v}^{w,P,\beta}(y,z;q)
=\sum_{r\in wW_J}(-\beta)^{\ell(w)-\ell(r)}
\left.N_{u,v}^{r,B,\beta}(y,z;q)\right|_{q_j=\beta^{-2},\ j\in J}.
\end{equation}
\end{corollary}

\begin{proof}
The rescaled complete-flag representatives are the polynomials
$\groth_w^q$ of this paper, by \eqref{eq:sigma-quantization} and the
rescaling in Lemma~\ref{lem:quantization}(3). The image of the rescaled
vector indexed by $r$ is $(-\beta)^{\ell(\lfloor r\rfloor_P)-\ell(r)}$
times the rescaled vector indexed by $\lfloor r\rfloor_P$.
The substitution $Q_j=1$ becomes $q_j=\beta^{-2}$.
Applying these observations to \eqref{eq:triple-parabolic} gives the claim.
\end{proof}

\begin{remark}
Thus parabolic triple products are obtained from the finite-rank
complete-flag coefficients by specialization and collection by output
cosets. Unlike the Peterson--Woodward comparison in
\cite{samuelquantum}, this is a sum over all degree lifts, not an
identification with one selected lift. The specialization is made in
the polynomial quantum ring: it is not defined on arbitrary Novikov
power series. Nor does it give a reduction at $q=0$, or a specialization
of \eqref{eq:beta-parabolic} at $\beta=0$. When starting with stabilized
polynomial expansions, one must first take their finite-rank image;
the theorem concerns the resulting Schubert coefficients.
\end{remark}

\section{Multiplying Grothendieck polynomials}\label{sec:algorithm}

This section explains how the Pieri formulas above are used to compute
products
\[
\groth_u(x;y)\,\groth_v(x;z)=\sum_w c^w_{u,v}(y,z)\,\groth_w(x;y)
\]
in the package \texttt{schubmult} \cite{schubmult}, together with their
quantum analogues $\groth^q_u(x;y)\groth^q_v(x;z)$. The choices are
independent: the quantization may be omitted, either or both of the
alphabets $y,z$ may be set to $0$, and one may take $z=y$. Each omitted
feature allows a simplification, described in
Subsection~\ref{sec:variants}. The method is the $K$-theoretic version of
the algorithm of \cite[Section~4]{samuelquantum}, and we follow the
notation there. It has two stages. First, Proposition~\ref{prop:phantom}
re-expresses $\groth_v(x;z)$ as an explicit $x$-dependent prefactor times
a linear combination of double Schubert polynomials in the formal
inverses $\overline{x_i}$. Second, the known transition expansion of
\cite[Theorem~4.5]{samuelquantum} writes each Schubert polynomial as a signed
sum of products of factorial elementary symmetric polynomials.
Distributing the prefactor among these layers gives the layer factors
$L_{p,k}$ below. Their multiplication rules, and those of
their quantizations, are given in Proposition~\ref{prop:layer-pieri}.

An earlier approach to quantum Grothendieck basis expansion is
\cite[Algorithm~3.28]{lenart2006quantum}: it repeatedly expands the lowest
homogeneous component in quantum Schubert polynomials and subtracts the
corresponding quantum Grothendieck terms. In contrast, the method here
uses this re-expression and layer decomposition on the $v$ side followed
by Pieri multiplication on the $u$ side, keeping the two coefficient
alphabets independent.

Throughout, $\sch_w(a;z)$ denotes the double Schubert polynomial in an
alphabet $a$, with $\sch_{w_0}(a;z)=\prod_{i+j\le n}(a_i-z_j)$ and
$\partial^a_i\sch_w=\sch_{ws_i}$ when $\ell(ws_i)<\ell(w)$. This is the
convention of \cite{samuelquantum}, in which the factorial elementary
symmetric polynomial of Section~\ref{sec:conventions} is
$E_{p,k}(a;z)=\sch_{c[p,k]}(a;z)$. By
\cite[Lemma~7.3]{samuelquantum},
\begin{equation}\label{eq:Ecirc}
E_{p,k}(a;z)=\sum_{m=0}^p(-1)^{p-m}h_{p-m}(z_1,\ldots,z_{k-p+1})\,
e_m(a_1,\ldots,a_k).
\end{equation}

\subsection{Layer factors}

For $k\ge1$ and $p\le k$, use the abbreviation
\[
L_{p,k}(x;z)
=(-1)^p\prod_{i=1}^k(1+\beta x_i)\,E_{p,k}(\overline x;z)
\]
for the factorial elementary layer factor with the corresponding part of
the prefactor in Proposition~\ref{prop:phantom}, where
$\overline x=(\overline{x_1},\overline{x_2},\ldots)$.
Thus $L_{p,k}=0$ for $p<0$; such factors occur in
Corollary~\ref{cor:vside}. For a set
$D=\{d_1<\cdots<d_{k-p+1}\}$ of positive integers, write
$L_{p,k}(x;z_D)=L_{p,k}(x;z_{d_1},\ldots,z_{d_{k-p+1}})$.

\begin{lemma}\label{lem:layer}
Let $0\le p\le k$, and recall $X_i=1+\beta x_i$.
In terms of the $X_i$,
\[
L_{p,k}(x;z)=\beta^{-p}\sum_{r=0}^k(-1)^{k-r}\,
h_{r-k+p}(1+\beta z_1,\ldots,1+\beta z_{k-p+1})\,e_r(X_1,\ldots,X_k).
\]
In particular, $L_{p,k}(x;z)\in\mathbb Z[\beta][x,z]$ is
symmetric in $x_1,\ldots,x_k$ and in $z_1,\ldots,z_{k-p+1}$. Also
$L_{k,k}=\mathcal E_{k,k}$, $L_{0,k}=X_1\cdots X_k$, and
$L_{p,k}|_{\beta=0}=\mathcal E_{p,k}|_{\beta=0}$.
\end{lemma}

\begin{proof}
Since $\beta\overline{x_i}=X_i^{-1}-1$, the subset formula gives
\[
\beta^pE_{p,k}(\overline x;z)
=E_{p,k}(X_1^{-1},\ldots,X_k^{-1};\,1+\beta z).
\]
Apply \eqref{eq:Ecirc} and use
$X_1\cdots X_k\,e_m(X_1^{-1},\ldots,X_k^{-1})=e_{k-m}(X_1,\ldots,X_k)$
to obtain the displayed expansion.
In each term of the defining subset sum,
$\overline{x_i}-z_j=-(x_i\fgn z_j)/X_i$; its distinct denominators
cancel against $X_1\cdots X_k$. This proves polynomiality.
Symmetry in $x$ follows from that of $E_{p,k}$, and symmetry in $z$
follows from \eqref{eq:Ecirc}. The cases $p=0$ and $p=k$ are immediate.
At $\beta=0$, homogeneity gives
$(-1)^pE_{p,k}(-x;z)=E_{p,k}(x;-z)$, as required.
\end{proof}

The quantum counterpart uses the quantum elementary polynomials
$\widehat e^{\,k}_r$ in the same factorial-elementary expansion:
\[
L^q_{p,k}(x;z)
=\beta^{-p}\sum_{r=0}^k(-1)^{k-r}
h_{r-k+p}(1+\beta z_1,\ldots,1+\beta z_{k-p+1})\,\widehat e^{\,k}_r,
\]
with $\tilde q_j=\beta^2q_j$, and $L^q_{p,k}=0$ for $p<0$. By Lemma~\ref{lem:layer}, this is precisely
$\mathcal Q(L_{p,k})$ with the rescaling of
Section~\ref{sec:quantum}.

For $u,w\in S_\infty$ and $k\ge1$, put
$n=|F_k(u,w)|+|O_k(u,w)|$ and define the alphabet
\[
\mathcal Z_k(u,w)=\bigl(y_{u(i)}:i\in F_k(u,w)\bigr)\,\sqcup\,
\bigl(-1/\beta\bigr)^{[|O_k(u,w)|]},
\]
with the multiset notation of Proposition~\ref{prop:top-pieri}.

\begin{proposition}[Pieri formula for layer factors]\label{prop:layer-pieri}
Let $u\in S_\infty$, $0\le p\le k$, and $r=k-p$. Then
\begin{enumerate}
\item[(a)] In the classical case,
\begin{multline*}
\groth_u(x;y)\,L_{p,k}(x;z)\\
=\sum_{w\in\Supp_k(u)}\beta^{\,d(u,w)-m_k(u,w)}
\frac{(-1)^{n-r}\beta^{|O_k(u,w)|}\,
E_{n-r,n}\bigl(\mathcal Z_k(u,w);z\bigr)}
{\prod_{i\in F_k(u,w)\cup O_k(u,w)}(1+\beta y_{u(i)})}\,
\groth_w(x;y),
\end{multline*}
where $n=|F_k(u,w)|+|O_k(u,w)|$. The apparent negative powers of
$\beta$ are canceled by $\beta^{|O_k(u,w)|}$.
\item[(b)] The same formula holds in the quantum case after replacing
$\groth$, $L_{p,k}$, and $\Supp_k(u)$ by $\groth^q$, $L^q_{p,k}$, and
$\Supp^q_k(u)$, and replacing $\beta^{d(u,w)-m_k(u,w)}$ by
$q^{\eta(u,w)}\beta^{|\gamma(u,w)|-m_k(u,w)}$.
\item[(c)] At $y=0$,
\[
\groth_u(x;0)\,e_p(x_1,\ldots,x_k)
=\sum_{w\in\Supp_k(u)}\beta^{\,d(u,w)-m_k(u,w)}(-\beta)^{r-|F_k(u,w)|}
\binom{|L_k(u,w)|}{r-|F_k(u,w)|}\groth_w(x;0),
\]
where $\binom{a}{b}=0$ unless $0\le b\le a$. The quantum version replaces
$\groth_u$, $e_p$, $\Supp_k(u)$, and $\beta^{d(u,w)-m_k(u,w)}$ by
$\groth^q_u$, $\mathcal Q(e_p(x_1,\ldots,x_k))$, $\Supp^q_k(u)$, and
$q^{\eta(u,w)}\beta^{|\gamma(u,w)|-m_k(u,w)}$, respectively.
\end{enumerate}
\end{proposition}

\begin{proof}
Write $F=F_k(u,w)$, $L=L_k(u,w)$, $O=O_k(u,w)$, $d=d(u,w)$, and
$m=m_k(u,w)$.
Theorem~\ref{thm:factorial-pieri} with $p=k$ and $z_1=a$ expands
$\groth_u(x;y)\mathcal E_{k,k}(x;a)$, with coefficient
\[
\beta^{d-m+|O|}\,
\frac{\prod_{Z\in\mathcal Z_k(u,w)}(a-Z)}
{\prod_{i\in F\cup O}(1+\beta y_{u(i)})}
\]
at $\groth_w(x;y)$, by \eqref{eq:W0}. For each $j\ge r$, compare
coefficients of $a^j$, multiply by $h_{j-r}(z_1,\ldots,z_{r+1})$, and sum.
Since
\[
\mathcal E_{k,k}(x;a)=X_1\cdots X_k\prod_{i=1}^k(a-\overline{x_i}),
\]
equation \eqref{eq:Ecirc} identifies the left side with
$\groth_u(x;y)L_{p,k}(x;z)$. On the right it gives
\begin{equation}\label{eq:layer-E}
\sum_{j=r}^n(-1)^{n-j}h_{j-r}(z_1,\ldots,z_{r+1})\,
e_{n-j}\bigl(\mathcal Z_k(u,w)\bigr)
=(-1)^{n-r}E_{n-r,n}\bigl(\mathcal Z_k(u,w);z\bigr),
\end{equation}
which proves (a). The quantum case follows by the
same coefficient comparison using Theorem~\ref{thm:quantum-factorial}
and the coefficient-linearity of $\mathcal Q$, proving (b).

For $y=0$, expand both sides of Proposition~\ref{prop:top-pieri} in powers
of $t$. The left side has
$\prod_{i\le k}(x_i+t)=\sum_p t^{k-p}e_p(x_1,\ldots,x_k)$, and by
\eqref{eq:top-pieri-coeff} the coefficient of $\groth_w(x;0)$ on the right is
$\beta^{d-m}t^{|F|}(1-\beta t)^{|L|}$. Comparing coefficients of
$t^r$ proves (c). For its quantum version, use
Corollary~\ref{cor:quantum-original} at $y=0$ and
$\Pi^q_k(x;t)=\sum_p t^{k-p}\mathcal Q(e_p(x_1,\ldots,x_k))$, which holds
because $\mathcal Q$ is linear over $t$.
\end{proof}

The alphabet $\mathcal Z_k(u,w)$ is the same for every $p$; decreasing
$p$ introduces the additional variables $z_2,\ldots,z_{r+1}$ into the
factorial elementary weight. This is the mechanism of the equivariant
Pieri rule of
\cite[Theorem~7.1]{samuelmolev}. The coefficient vanishes when $r>n$.
\texttt{schubmult} evaluates
$E_{n-r,n}(\mathcal Z_k(u,w);z)$ by the subset recursion for factorial
elementary symmetric polynomials, in the coordinates $1+\beta Z$ and
$1+\beta z_j$, where the alphabet has entries $1+\beta y_{u(i)}$ and $0$.

\subsection{Re-expression using double Schubert polynomials}

Let $\pi^{\beta,z}_i f=\partial^z_i\bigl((1+\beta z_{i+1})f\bigr)$ be the
operator $\pi^\beta_i$ acting on the $z$ variables. In the coordinates
$Z_j=(1+\beta z_j)^{-1}$ of Subsection~\ref{sec:coords}, a direct
computation gives $\bar\pi^Z_i=-\beta^{-1}\pi^{\beta,z}_i$. Thus
Lemma~\ref{lem:left-action}, with $A=Z$ and $\mathbf G_w=\beta^{\ell(w)}\groth_w$,
says that
\begin{equation}\label{eq:z-action}
\pi^{\beta,z}_i\groth_w(x;z)=\groth_{s_iw}(x;z)\qquad\text{if }\ell(s_iw)<\ell(w).
\end{equation}

We use the dominant permutations of \cite[Definition~4.1]{samuelquantum}. For
$v\in S_\infty$, $\mu(v)$ is the minimal dominant permutation above $v$ in
the right weak order, and $\widetilde\mu(v)$ is the minimal strict dominant
one \cite[Proposition~4.3]{samuelquantum}. Both $\mu=\mu(v^{-1})$ and
$\mu=\widetilde\mu(v^{-1})$ have the form $\mu=v^{-1}\cdot y$ with lengths adding,
that is, $\ell(v\mu)=\ell(\mu)-\ell(v)$.

The following identity retains an $x$-dependent prefactor, so it is not
an expansion in the double Schubert basis. Its usefulness is that each
Schubert term admits the known layer decomposition of
\cite[Theorem~4.5]{samuelquantum}, as used in Corollary~\ref{cor:vside} below.

\begin{proposition}[Re-expression using double Schubert polynomials]\label{prop:phantom}
Let $v\in S_\infty$, and let $\mu$ be a dominant permutation with
$\ell(v\mu)=\ell(\mu)-\ell(v)$. Let $\lambda=\code(\mu)$, with nonzero parts
$\lambda_1\ge\cdots\ge\lambda_L>0$. Then
\[
\groth_v(x;z)=\prod_{i=1}^L\prod_{j=1}^{\lambda_i}(1+\beta x_j)\;
\sum_\xi c^\mu_{v,\xi}(z)\,\sch_\xi(\overline x;z),
\]
where the sum is over the $\xi$ with $\ell(\xi\mu)=\ell(\mu)-\ell(\xi)$ and
$\ell(\xi)\ge\ell(v)$, and
$c^\mu_{v,\xi}\in\beta^{\ell(\xi)-\ell(v)}\,\mathbb Z[1+\beta z_1,1+\beta z_2,\ldots]$.
\end{proposition}

\begin{proof}
By \cite[Lemma~7.4]{samuelquantum}, $\mu^{-1}$ is dominant and its diagram
consists of the cells $(j,i)$ with $j\le\lambda_i$. By
\cite[Eq.~(6.1)]{Weigandt2021},
$\groth_{\mu^{-1}}(x;z)=\prod_{i}\prod_{j\le\lambda_i}(x_j\fgn z_i)$.
By \cite[Lemma~7.4]{samuelquantum}, the same holds for
$\sch_{\mu^{-1}}(a;z)$ with $a_j-z_i$ in place of $x_j\fgn z_i$. Since $x\fgn z=-(1+\beta x)(\overline x-z)$,
\[
\groth_{\mu^{-1}}(x;z)=(-1)^{\ell(\mu)}\prod_{i=1}^L\prod_{j=1}^{\lambda_i}(1+\beta x_j)\;
\sch_{\mu^{-1}}(\overline x;z).
\]
Let $v\mu=s_{i_1}\cdots s_{i_m}$ be reduced, with $m=\ell(\mu)-\ell(v)$.
Then $v=s_{i_1}\cdots s_{i_m}\mu^{-1}$, and each left multiplication
lowers the length. By \eqref{eq:z-action},
$\groth_v=\pi^{\beta,z}_{i_1}\cdots\pi^{\beta,z}_{i_m}\groth_{\mu^{-1}}$.

The operators act only on $z$, so the prefactor in $x$ passes through them.
For $c\in\mathbb Z[\beta][1+\beta z]$, the Leibniz rule gives
\[
\pi^{\beta,z}_i\bigl(c\,\sch_\xi\bigr)
=\partial^z_i\bigl((1+\beta z_{i+1})c\bigr)\,\sch_\xi
+s^z_i\bigl((1+\beta z_{i+1})c\bigr)\,\partial^z_i\sch_\xi .
\]
Here $\partial^z_i\sch_\xi(a;z)$ equals $-\sch_{s_i\xi}(a;z)$ if
$\ell(s_i\xi)<\ell(\xi)$, and $0$ otherwise. This follows from the symmetry
\[
\sch_\xi(a;z)=(-1)^{\ell(\xi)}\sch_{\xi^{-1}}(z;a).
\]
Also $\partial^z_i$ maps $\mathbb Z[\beta][1+\beta z]$ to
$\beta\,\mathbb Z[\beta][1+\beta z]$. By induction, every $\xi$ that occurs is
obtained from $\mu^{-1}$ by length-decreasing left multiplications, and its
coefficient lies in $\mathbb Z[\beta][1+\beta z]$. If $\mu^{-1}=a\xi$ is
reduced and $\ell(s_i\xi)<\ell(\xi)$, then $\mu^{-1}=(as_i)(s_i\xi)$ is
reduced. Hence $\ell(\xi^{-1})+\ell(\xi\mu)=\ell(\mu)$, which is the stated
condition.

Finally, give $x$ and $z$ degree $1$ and $\beta$ degree $-1$. Then
$\groth_v$ is homogeneous of degree $\ell(v)$, $1+\beta x_j$ and
$1+\beta z_t$ have degree $0$, and $\sch_\xi(\overline x;z)$ is homogeneous of
degree $\ell(\xi)$. Each step above preserves homogeneity, so
$c^\mu_{v,\xi}$ is homogeneous of degree $\ell(v)-\ell(\xi)$. An element of
$\mathbb Z[\beta][1+\beta z]$ of this degree lies in
$\beta^{\ell(\xi)-\ell(v)}\mathbb Z[1+\beta z]$, and it is $0$ if
$\ell(\xi)<\ell(v)$.
\end{proof}

\begin{remark}\label{rem:phantoms}
\texttt{schubmult} computes the coefficients $c^\mu_{v,\xi}$
combinatorially, in the routine \linebreak[1]\texttt{dgroth\_\allowbreak phantom\_\allowbreak expansion}. Take the
reduced word of $v\mu$ that is a product of decreasing runs
$s_{j+c-1}\cdots s_{j+1}s_j$ read from its code. Since $1+\beta z_{t}$ is
$s_i$-invariant for $t\ne i,i+1$,
\[
\pi^{\beta,z}_{j+c-1}\cdots\pi^{\beta,z}_{j}
=\partial^z_{j+c-1}\cdots\partial^z_{j}\circ\prod_{t=j+1}^{j+c}(1+\beta z_t).
\]
So the computation alternates between ordinary divided differences and
multiplications by the ``phantom'' factors $1+\beta z_t$. A divided
difference either acts on $\sch_\xi$, relabels a phantom by $s_i$, or
consumes a phantom, since $\partial^z_i(1+\beta z_t)=\beta(\delta_{t,i}-\delta_{t,i+1})$.
The states are pairs consisting of $\xi$ and a multiset of phantoms, with integer
multiplicities, and no polynomial arithmetic is needed. For
$\mu=\mu(v^{-1})$ and all $v\in S_n$ with $n\le6$, every multiplicity of
$(-1)^{\ell(v)}c^\mu_{v,\xi}$ is nonnegative. We do not know a proof of this
positivity in general.
\end{remark}

For $y=z=0$, \texttt{schubmult} instead uses the expansion
\begin{equation}\label{eq:transition}
\groth_v(x;0)=\sum_{v'}a_{v,v'}\,\sch_{v'}(x),\qquad
a_{v,v'}\in\beta^{\ell(v')-\ell(v)}\mathbb Z_{\ge0},
\end{equation}
of single Grothendieck polynomials in single Schubert polynomials. In the
normalization of Lascoux and Sch\"utzenberger, these coefficients alternate
in sign \cite{lascoux2001transition}, and
the identity $\groth_v(x;0)=(-\beta)^{-\ell(v)}\mathfrak G_v(-\beta x)$
from the proof of Lemma~\ref{lem:quantization} converts this to \eqref{eq:transition}.

Recall from \cite[Definition~4.4]{samuelquantum} the relation
$u\Tom{i}v$: there are distinct $b_1,\ldots,b_t\ne i$ with
$v=ut_{ib_1}\cdots t_{ib_t}$ and each partial product increasing the length by
one. For such a pair, $\ell(u,v)=t$,
$\varsigma_i(u,v)=\#\{j:b_j<i\}$ (denoted $\sigma_i$ in \cite{samuelquantum}),
and $D_i(u,v)=\{u(i),u(b_1),\ldots,u(b_t)\}$.

\begin{corollary}[The $v$-side expansion]\label{cor:vside}
With $v,\mu,\lambda,L$ as in Proposition~\ref{prop:phantom},
\[
\groth_v(x;z)=\sum_\xi c^\mu_{v,\xi}(z)
\sum_{1=v_0\Tom{1}v_1\Tom{2}\cdots\Tom{L}v_L=\xi\mu}\ \prod_{i=1}^L
(-1)^{\varsigma_i+\lambda_i-\ell_i}\,
L_{\lambda_i-\ell_i,\lambda_i}\bigl(x;z_{D_i}\bigr),
\]
where $\ell_i=\ell(v_{i-1},v_i)$, $\varsigma_i=\varsigma_i(v_{i-1},v_i)$, and
$D_i=D_i(v_{i-1},v_i)$. If $\lambda_1>\cdots>\lambda_L$, for instance if
$\mu=\widetilde\mu(v^{-1})$, the same identity holds with $\groth^q_v$ and
$L^q_{p,k}$ in place of $\groth_v$ and $L_{p,k}$.
\end{corollary}

\begin{proof}
Since $\mu=\xi^{-1}\cdot(\xi\mu)$ is reduced,
\cite[Theorem~4.5]{samuelquantum} applies to each $\sch_\xi(a;z)$. It
expresses $\sch_\xi(a;z)$ as the sum over chains from $1$ to $\xi\mu$ of
$\prod_i(-1)^{\varsigma_i}E_{\lambda_i-\ell_i,\lambda_i}(a;z_{D_i})$.
Substitute $a=\overline x$, assign the factor
$\prod_{j\le\lambda_i}(1+\beta x_j)$ of Proposition~\ref{prop:phantom} to
the $i$th layer, and use the definition of $L_{p,k}$.

For the quantum statement, take $n>\lambda_1$. Lemma~\ref{lem:layer}
expands layer $i$ in the $e_r(X_1,\ldots,X_{\lambda_i})$.
If the $\lambda_i$ are distinct, each product over $i$ is therefore a
combination of the standard elementary monomials
$\prod_je_{r_j}(X_1,\ldots,X_j)$, with $r_j=0$ for $j\notin\{\lambda_i\}$.
The coefficients lie in $\mathbb Z[\beta^{\pm1},z]$, and $\mathcal Q$ is
linear over them. On these monomials $\mathcal Q$ is multiplicative by
definition, so applying $\mathcal Q$ to both sides replaces every factor by
its quantization and $\groth_v$ by $\groth^q_v$.
\end{proof}

The hypothesis of distinct parts in the quantum case cannot be dropped. For a
repeated part, the product of two layer factors in the same variables is not
a combination of standard elementary monomials, and $\mathcal Q$ is not
multiplicative on it; compare \cite[Lemma~7.4]{samuelquantum}.

\subsection{The algorithm}

For $u,w\in S_\infty$, $0\le p\le k$, and a finite set $D$ with
$|D|=k-p+1$, let $C_{p,k}(u,w;z_D)$ denote the coefficient of $\groth_w$ in
Proposition~\ref{prop:layer-pieri} with $z_D$ in place of
$(z_1,\ldots,z_{k-p+1})$. In the quantum case, it is the coefficient of
$\groth^q_w$, including $q^{\eta(u,w)}$.

\begin{method}[\textsc{grothmult}$(u,v)$]\label{method:grothmult}
The method computes $\groth_u(x;y)\groth_v(x;z)$, or
$\groth^q_u(x;y)\groth^q_v(x;z)$, in the basis $\{\groth_w(x;y)\}$, or
$\{\groth^q_w(x;y)\}$.
\begin{enumerate}
\item (Shape.) Put $\mu=\mu(v^{-1})$ in the classical case and
$\mu=\widetilde\mu(v^{-1})$ in the quantum case. Let
$\lambda=\code(\mu)$ have nonzero parts $\lambda_1\ge\cdots\ge\lambda_L$.
\item (Schubert re-expression.) Compute the coefficients $c^\mu_{v,\xi}$ of
Proposition~\ref{prop:phantom} as in Remark~\ref{rem:phantoms}. Call the
permutations $\xi\mu$ the \emph{tops}.
\item ($v$-side transitions.) For $i=L,L-1,\ldots,1$, let $\mathcal T_i$
be the set of transitions $v_{i-1}\Tom{i}v_i$ that occur as the $i$th step
of a chain in Corollary~\ref{cor:vside} with $\ell_j\le\lambda_j$ for all
$j$; the other chains contribute $0$. List $\mathcal T_i$, indexed by
$v_i$, with the data $\ell_i,\varsigma_i,D_i$. All tops share the shape
$\lambda$, so they share these lists.
\item ($u$-side, top-down.) Maintain a front of nodes $(w,\nu)$ with
coefficients. Initialize it with the nodes $(u,\xi\mu)$ with coefficients
$c^\mu_{v,\xi}$. For $i=L,L-1,\ldots,1$, replace each node $(w,v_i)$ with
coefficient $c$ by the following contributions. For each transition
$v_{i-1}\Tom{i}v_i$ in $\mathcal T_i$ and each $w'\in\Supp_{\lambda_i}(w)$, or
$w'\in\Supp^q_{\lambda_i}(w)$ in the quantum case, add
\[
(-1)^{\varsigma_i+\lambda_i-\ell_i}\,c\;
C_{\lambda_i-\ell_i,\lambda_i}(w,w';z_{D_i})
\]
to the coefficient of $(w',v_{i-1})$. Merge equal nodes. Nodes with zero
coefficient may be discarded, but this pruning is optional.
\item (Output.) After layer $1$, every node has the form $(w,1)$. Its
coefficient is $c^w_{u,v}$.
\end{enumerate}
\end{method}

In Step~3, \texttt{schubmult} instead builds dictionaries from the tops by
\cite[Methods~4.9 and~4.10]{samuelquantum}. Their edge condition discards
some further chains. For $v=15234$, for example, it discards two chains
that differ by exchanging the layers of the equal parts
$\lambda_1=\lambda_2$, and whose contributions cancel. The analysis below
uses the sets $\mathcal T_i$.

\begin{proposition}\label{prop:algorithm-correct}
Method~\ref{method:grothmult} returns the coefficients of the expansion of
$\groth_u(x;y)\groth_v(x;z)$ in the basis $\groth_w(x;y)$, and of
$\groth^q_u(x;y)\groth^q_v(x;z)$ in the basis $\groth^q_w(x;y)$.
\end{proposition}

\begin{proof}
Multiply Corollary~\ref{cor:vside} by $\groth_u(x;y)$, or by
$\groth^q_u(x;y)$ in the quantum case. The layer factors commute, so for
each chain the product may be formed starting from the factor with $i=L$.
After layers $L,\ldots,i$ have been processed, the coefficient of a node
$(w,v_{i-1})$ is the sum, over tops and over partial chains
$v_{i-1}\Tom{i}\cdots\Tom{L}v_L=\xi\mu$ with steps in
$\mathcal T_i,\ldots,\mathcal T_L$, of $c^\mu_{v,\xi}$ times the signed
coefficient of $\groth_w$ in the product of $\groth_u$ with the
corresponding layer factors. This follows by induction from
Proposition~\ref{prop:layer-pieri}. At $i=1$ these are exactly the chains of
Corollary~\ref{cor:vside} with $\ell_j\le\lambda_j$ for all $j$, and the
remaining chains contribute $0$. Summing over them gives the claim.
\end{proof}

We measure running time on an algebraic RAM. Let $K=\mathbb Q(\beta,y,z,q)$,
with $q$ omitted in the classical case. The machine is a word RAM whose words
have $O(n\log n)$ bits, enough to address $2^{O(n\log n)}$ memory cells,
together with registers holding elements of $K$. Each word operation and
each field operation in $K$ takes unit time. The words hold permutations,
multiplicities, exponents, and memory addresses. The input is a pair $u,v$
in one-line notation; $n$ is the smallest integer such that $u,v\in S_n$.
The output is the list of
coefficients $c^w_{u,v}\in K$ of the product, indexed by $w$. If an
algorithm never branches on a field value,
its field operations form an arithmetic circuit with division, whose inputs
are $\beta$, the $y_j$, $z_j$, $q_j$, and rational constants, and the
outputs are nodes of this circuit.

\begin{theorem}[Time complexity of multiplication]\label{thm:time-complexity}
Let $u,v$ have minimal rank $n$, so $n$ is the smallest integer such that
$u,v\in S_n$, and write
\[
\groth^q_u(x;y)\groth^q_v(x;z)=\sum_wc^w_{u,v}\,\groth^q_w(x;y).
\]
Then $c^w_{u,v}=0$ unless $w\in S_{2n-1}$. Method~\ref{method:grothmult}
can be implemented, without branching on field values, so that it computes
all $c^w_{u,v}$ in time
\[
n^{O(1)}\bigl((2n-1)!\,n!\bigr)^2=2^{O(n\log n)}.
\]
In particular, a word RAM without field registers computes, in the same
time, an arithmetic circuit with division whose outputs are the
$c^w_{u,v}$. The same holds for the classical product, with $\groth$ in
place of $\groth^q$.
\end{theorem}

\begin{proof}
All constants implied by $O(\cdot)$ are absolute. Let $\mu$ and $\lambda$ be
as in Step~1 of Method~\ref{method:grothmult}, and put
$m=\ell(\mu)-\ell(v)$.

\emph{Step 1.} Each step of the recursions defining $\mu(v^{-1})$ and
$\widetilde\mu(v^{-1})$ in \cite[Definition~4.1]{samuelquantum} replaces a
permutation $w$ by $ws_i$, where $\code_{i+1}(w)>0$ and
$\ell(ws_i)=\ell(w)+1$. If $w\in S_n$, then $\code_j(w)\le n-j$ for all $j$,
so $i\le n-2$ and $ws_i\in S_n$. Hence $\mu\in S_n$. There are at most
$\binom n2$ steps, each of cost $n^{O(1)}$. Moreover $\lambda_1\le n-1$,
$L\le n-1$, and $m\le\binom n2$.

\emph{Step 2.} The re-expression of Proposition~\ref{prop:phantom} is
computed once, before the main loop. Its coefficients enter Step~4 through
the initial front and are afterwards only multiplied by layer coefficients
and added.
Fix a reduced word $v\mu=s_{i_1}\cdots s_{i_m}$. Since $v\mu\in S_n$, every
$i_j\le n-1$. By the proof of Proposition~\ref{prop:phantom},
\[
\prod_{i=1}^L\prod_{j=1}^{\lambda_i}(1+\beta x_j)^{-1}\;\groth_v(x;z)
=\pi^{\beta,z}_{i_1}\cdots\pi^{\beta,z}_{i_m}
\Bigl((-1)^{\ell(\mu)}\sch_{\mu^{-1}}(\overline x;z)\Bigr),
\]
and we apply the operators from right to left. A divided difference is not
an operation of the model, so we use the phantom representation of
Remark~\ref{rem:phantoms}. The current expression is stored as
\[
\sum_{(\xi,A)}a_{\xi,A}\,\Phi_A\,\sch_\xi(\overline x;z),\qquad
\Phi_A=\prod_{t\in A}(1+\beta z_t),\quad a_{\xi,A}\in K,
\]
where $A$ runs over finite multisets of positive integers, and the
coefficients are kept in a balanced search tree keyed by $(\xi,A)$.
Initially the only key is $(\mu^{-1},\varnothing)$, with coefficient
$(-1)^{\ell(\mu)}$. Multiplication by $1+\beta z_{i+1}$ adds $i+1$ to
every $A$. To apply $\partial^z_i$ to a term, write
$\Phi_A=f_1\cdots f_r$ with $r=|A|$ and $f_j=1+\beta z_{t_j}$, and use
\[
\partial^z_i(f_1\cdots f_r\,g)
=\sum_{j=1}^r s^z_i(f_1\cdots f_{j-1})\,\partial^z_i(f_j)\,
f_{j+1}\cdots f_r\,g+s^z_i(f_1\cdots f_r)\,\partial^z_ig .
\]
Here $\partial^z_if_j=\beta(\delta_{t_j,i}-\delta_{t_j,i+1})$, and
$\partial^z_i\sch_\xi(\overline x;z)$ is $-\sch_{s_i\xi}(\overline x;z)$ or
$0$, as in the proof of Proposition~\ref{prop:phantom}. Thus the term with
key $(\xi,A)$ is replaced by at most $|A|+1$ terms, whose keys are computed
from $(\xi,A)$ and $i$, and whose coefficients are $\pm\beta a_{\xi,A}$ or
$-a_{\xi,A}$. Each costs $O(1)$ field operations and one search-tree
update.

Every $\xi$ that occurs is obtained from $\mu^{-1}\in S_n$ by left
multiplications by simple reflections $s_i$ with $i\le n-1$, so
$\xi\in S_n$. Every $A$ has at most $m$ elements, all in
$\{1,\ldots,n\}$, since each letter adds one element $i+1\le n$ and $s_i$
preserves $\{1,\ldots,n\}$. Hence there are at most $n!\binom{m+n}{n}$ keys,
and a search-tree operation costs $n^{O(1)}$. Each of the $m$ letters
therefore costs $n^{O(1)}\,n!\binom{m+n}{n}$ operations. Finally,
$c^\mu_{v,\xi}=\sum_Aa_{\xi,A}\Phi_A$ costs $O(n^2)$ further field
operations per key. Since $m+n\le n^2$ and $(2n-1)!\ge n^n$,
\[
\binom{m+n}{n}\le(m+n)^n\le n^{2n}\le\bigl((2n-1)!\bigr)^2,
\]
so Step~2 costs $n^{O(1)}\,n!\,\bigl((2n-1)!\bigr)^2$ operations. It
produces at most $n!$ tops $\xi\mu\in S_n$.

\emph{Step 3.} The vertices of a chain in Corollary~\ref{cor:vside} lie
below its top in the Bruhat order, so they lie in $S_n$. So do the
intermediate permutations $v_{i-1}t_{ib_1}\cdots t_{ib_j}$ of each
transition, and hence its list $(b_1,\ldots,b_t)$ consists of distinct
elements of $\{1,\ldots,n\}\setminus\{i\}$. There are at most
$\sum_{t\ge0}(n-1)!/(n-1-t)!\le e\,(n-1)!$ such lists. A transition is
determined by either endpoint together with its list, and testing whether
a list defines a transition from a given permutation costs $n^{O(1)}$.
Let $R_0=\{1\}$, and let $R_i$ be the set of $v\in S_n$ with $v'\Tom{i}v$
and $\ell(v',v)\le\lambda_i$ for some $v'\in R_{i-1}$. Let $B_L$ be the set
of tops in $R_L$. For $i=L,\ldots,1$, let $\mathcal T_i$ be the set of
transitions $v'\Tom{i}v$ with $\ell(v',v)\le\lambda_i$, $v'\in R_{i-1}$,
and $v\in B_i$, and let $B_{i-1}$ be the set of their sources. By
descending induction on $i$, the set $B_i$ consists of the elements of
$R_i$ from which a top can be reached by transitions
$\Tom{i+1},\ldots,\Tom{L}$ with $\ell_j\le\lambda_j$. Hence
$\mathcal T_i$ is the set of Step~3 of Method~\ref{method:grothmult}.
Trying every list at every element of every $R_{i-1}$ computes all $R_i$,
$B_i$, and $\mathcal T_i$, with their data, using
$n^{O(1)}\,n!\,(n-1)!$ operations.

\emph{Supports.} Let $w\in S_N$ with $N\ge n$, and let $1\le k\le n-1$.
By Lemma~\ref{lem:rank}, applied with $N+1$ in place of $n$, every label
$(a,b)$ of a $k$-chain from $w$ satisfies $a\le k<b\le N+1$, and every
vertex lies in $S_{N+1}$. By Theorem~\ref{thm:quantum-top}, distinct
$k$-chains from $w$ have distinct endpoints, so there are at most $(N+1)!$
of them. Conditions (P0)--(P2) and the edge condition are inherited by
initial segments. Hence the $k$-chains from $w$ form a rooted tree under
extension by one label, which we search depth first. By (P0), a chain has
at most $k(N+1-k)$ labels, and each chain has at most $k(N+1-k)$ candidate
extensions. A candidate is tested by the edge criterion of
\cite[Lemma~2.2]{naito2024pieri} and by the conditions in (P0)--(P2) that
involve the new label, at cost $N^{O(1)}$. Recording endpoints, $\eta$, and
$|\gamma|$ along the way gives $\Supp^q_k(w)$ with these data, using
$N^{O(1)}(N+1)!$ operations. In the classical case we use only Bruhat
edges. By Lemma~\ref{lem:bruhat-chains}, whose proof marks every $k$-chain
with at most $k$ marks, the endpoints of the Bruhat $k$-chains from $w$
form $\Supp_k(w)$.

\emph{Step 4.} Before layer $i$ is processed, every $u$-side permutation
lies in $S_{n+L-i}$. This holds for $i=L$, and by the preceding paragraph
each layer raises the index by at most one, since $\lambda_i\le n-1$. After
all $L\le n-1$ layers, every output node $(w,1)$ has $w\in S_{2n-1}$, so
Proposition~\ref{prop:algorithm-correct} gives the vanishing statement.
Every front has at most $(2n-1)!\,n!$ nodes, and every support computation
has $N+1\le 2n-1$.

For a node $(w,v_i)$ with coefficient $c$, we compute the support of $w$
once. We then treat each pair consisting of a $w'$ in the support and a
transition in $\mathcal T_i$ into $v_i$; there are at most
$(2n-1)!\cdot e\,(n-1)!$ such pairs. Put $k=\lambda_i$ and
$s=|F_k(w,w')|+|O_k(w,w')|\le k$. By Proposition~\ref{prop:layer-pieri},
the coefficient $C_{k-\ell_i,k}(w,w';z_{D_i})$ is $0$ if $\ell_i>s$. Otherwise
it is a signed product of three factors. The first is a power of $\beta$,
times $q^{\eta(w,w')}$ in the quantum case, with exponents bounded by
$n^{O(1)}$. The second is the inverse of a product of at most $k$ factors
$1+\beta y_a$. The third is $E_{s-\ell_i,s}(\mathcal Z_k(w,w');z_{D_i})$,
whose alphabet consists of variables $y_a$ and copies of $-1/\beta$. We
evaluate $E_{p',s}(a;z)$, where $p'=s-\ell_i$, by the recursion
\[
E_{j,t}=E_{j,t-1}+(a_t-z_{t-j+1})\,E_{j-1,t-1},\qquad E_{0,t}=1,\quad
E_{j,j-1}=0,
\]
over $0\le j\le p'$ and $j\le t\le j+\ell_i$. The recursion follows from the
definition by separating the subsets with $i_j=t$. It involves only
$z_1,\ldots,z_{\ell_i+1}$, which are replaced by $z_{D_i}$, and it uses
$O(s^2)$ field operations. Thus each contribution costs $n^{O(1)}$ field
operations, and adding it to the next front costs one field operation and
$n^{O(1)}$ word operations. A layer therefore costs
$n^{O(1)}\bigl((2n-1)!\bigr)^2\,n!\,(n-1)!$ operations, and Step~4 costs
$n^{O(1)}\bigl((2n-1)!\,n!\bigr)^2$.

\emph{Total.} Steps~1--3 cost $n^{O(1)}\,n!\,\bigl((2n-1)!\bigr)^2$,
so the running time is $n^{O(1)}((2n-1)!\,n!)^2$. This is $2^{O(n\log n)}$,
because $\log((2n-1)!\,n!)=O(n\log n)$. The optional zero pruning in
Step~4 is omitted, so no step branches on a field value. The only divisions
are by $\beta$ and by products of factors $1+\beta y_a$, which are nonzero
in $K$. Replacing each field operation by the creation of a gate, which
takes $O(1)$ word operations, gives the circuit within the same time.
\end{proof}

The chosen top-down order initializes the front with the coefficients
$c^\mu_{v,\xi}$ at the tops $\xi\mu$. A bottom-up traversal, following our
earlier algorithm \cite[Method~4.11]{samuelquantum}, would instead apply
these coefficients upon reaching the tops. Both orders merge
contributions at equal nodes.

\subsection{Variants and optimizations}\label{sec:variants}

Each feature that is absent simplifies the computation.
\begin{itemize}
\item \emph{No quantization.} The smaller shape $\mu(v^{-1})$ is allowed,
with repeated parts, and the supports are $\Supp_k(w)$ rather than
$\Supp^q_k(w)$.
\item \emph{$y=0$.} The denominators $1+\beta y_{u(i)}$ disappear, and
$\mathcal Z_k(u,w)=0^{[|F_k(u,w)|]}\sqcup(-1/\beta)^{[|O_k(u,w)|]}$.
All arithmetic takes place in $\mathbb Z[\beta,z]$ (with $q$ in the quantum case).
\item \emph{$z=0$.} The phantom factors become $1$, so
$c^\mu_{v,\xi}\in\beta^{\ell(\xi)-\ell(v)}\mathbb Z$, and the factorial
elementary weights reduce to ordinary elementary symmetric polynomials:
$E_{n-r,n}(\mathcal Z_k(u,w);0)=e_{n-r}(\mathcal Z_k(u,w))$.
\item \emph{$y=z=0$.} \texttt{schubmult} (the routines \texttt{grothmult\_py}
and \texttt{grothmult\_q}) uses the expansion \eqref{eq:transition} in place of
Proposition~\ref{prop:phantom}. It then uses the Schubert transition expansion of
\cite{samuelquantum} for each $v'$, with shape $\mu(v'^{-1})$ or
$\widetilde\mu(v'^{-1})$, so the layer factors are $e_p(x_1,\ldots,x_k)$
or their quantizations. The layer coefficients are the closed binomial
forms of Proposition~\ref{prop:layer-pieri}, which lie in $\mathbb Z[\beta]$,
or in $\mathbb Z[\beta,q]$. In the quantum case, \eqref{eq:transition} is
quantized termwise, and Corollary~\ref{cor:vside} with $z=0$ and strict
shape shows that $\mathcal Q(\sch_{v'}(x))$ is the corresponding sum of
products of $\mathcal Q(e_p(x_1,\ldots,x_k))$.
\item \emph{$z=y$.} This is a specialization, and the algorithm is unchanged.
\end{itemize}

\begin{remark}
For quantum double Schubert polynomials, \cite{samuelquantum} uses an
intermediate ``medium'' shape between $\mu(v^{-1})$ and $\widetilde\mu(v^{-1})$.
A repeated pair of columns is allowed when there is room for it, and it is
multiplied out by a doubled Pieri formula. A $K$-theoretic doubled Pieri
formula would allow the same reduction of the shape here. We do not
pursue this.
\end{remark}

\begin{example}
Take $u=21$ and $v=3142$. The descents of $v$ are $1$ and $3$, so $v$
is not a one-column Pieri factor. Here $v^{-1}=2413$, $\mu=\mu(v^{-1})=4213$,
and $\lambda=(3,1)$. Proposition~\ref{prop:phantom} gives just two nonzero
coefficients: $c^\mu_{v,3241}=-\beta$ with top $1$, and
$c^\mu_{v,3142}=-(1+\beta z_1)$ with top $s_1$.
The chain to $1$ is empty in both layers. The chains to $s_1$ are
$1\Tom{1}s_1\Tom{2}s_1$ and $1\Tom{1}1\Tom{2}s_1$; in the latter,
the transposition $(2,1)$ contributes $\varsigma_2=1$.
Thus Corollary~\ref{cor:vside} gives, suppressing $x$ in the layer factors,
\begin{align*}
\groth_{3142}(x;z)
={}&-\beta L_{3,3}(z_1)L_{1,1}(z_2)\\
&+(1+\beta z_1)\bigl(L_{2,3}(z_1,z_2)L_{1,1}(z_1)
-L_{3,3}(z_1)L_{0,1}(z_1,z_2)\bigr).
\end{align*}
On the $u$ side we apply Proposition~\ref{prop:layer-pieri}(a) first at
width $1$, then at width $3$. For instance, the width-$1$ step in the
first term is
\[
\groth_{21}(x;y)L_{1,1}(z_2)
=(z_2\fgn\overline{y_2})\groth_{21}(x;y)
+\bigl(1+\beta(z_2\fgn\overline{y_2})\bigr)\groth_{312}(x;y).
\]
After the width-$3$ step, collecting the three terms gives six nonzero coefficients.
Rewriting this in the form of the positivity conjecture, we have
\[
\groth_{21}(x;y)\groth_{3142}(x;z)=\sum_w c^w_{21,3142}\groth_w(x;y),
\]
with the following coefficients (recall that $a\fgn b=a+b+\beta ab$):
\[
\begin{array}{c|l}
w & c^w_{21,3142}\\ \hline
21   & (z_1\fgn\overline{y_2})(z_2\fgn\overline{y_2})
       \bigl((z_2\fgn\overline{y_1})\fgn(z_1\fgn\overline{y_3})\bigr)\\
2143 & (z_1\fgn\overline{y_2})(z_2\fgn\overline{y_2})
       \bigl(1+\beta(z_2\fgn\overline{y_1})\bigr)\bigl(1+\beta(z_1\fgn\overline{y_3})\bigr)\\
312  & \bigl(1+\beta(z_1\fgn\overline{y_2})\bigr)(z_2\fgn\overline{y_1})(z_2\fgn\overline{y_2})\\
     & \quad{}+\bigl(1+\beta(z_2\fgn\overline{y_2})\bigr)(z_1\fgn\overline{y_3})
       \bigl((z_1\fgn\overline{y_2})\fgn(z_2\fgn\overline{y_1})\bigr)\\
3142 & \bigl(1+\beta(z_1\fgn\overline{y_2})\bigr)\bigl(1+\beta(z_2\fgn\overline{y_1})\bigr)
       \bigl((z_2\fgn\overline{y_2})\fgn(z_1\fgn\overline{y_3})\bigr)\\
4123 & \bigl((z_1\fgn\overline{y_2})\fgn(z_2\fgn\overline{y_1})\bigr)
       \bigl(1+\beta(z_2\fgn\overline{y_2})\bigr)\bigl(1+\beta(z_1\fgn\overline{y_3})\bigr)\\
4132 & \bigl(1+\beta(z_1\fgn\overline{y_2})\bigr)\bigl(1+\beta(z_2\fgn\overline{y_1})\bigr)
       \bigl(1+\beta(z_2\fgn\overline{y_2})\bigr)\bigl(1+\beta(z_1\fgn\overline{y_3})\bigr).
\end{array}
\]
At $y=z=0$ only $w=4132$ survives, with coefficient $1$.
\end{example}

\bibliographystyle{acm} 
\bibliography{formschub}

\end{document}